\documentclass[review,12pt]{elsarticle}
\usepackage{lmodern}
\usepackage{amsmath}
\usepackage{amsfonts}
\usepackage{geometry}   
\usepackage{comment}
\usepackage[parfill]{parskip}    
\usepackage{graphicx}
\usepackage{lmodern,amsmath,booktabs,enumitem}
\usepackage{multirow}
\usepackage{amssymb}
\usepackage{placeins}
\usepackage{epstopdf}
\usepackage{psfrag}

\usepackage{babel} \usepackage[babel=true]{microtype} \usepackage[hidelinks]{hyperref} 
\hypersetup{colorlinks=true, urlcolor=red} 

\newcommand {\bea}{\begin{eqnarray}}
\newcommand {\ea}{\end{eqnarray}}

\newtheorem{lemma}{Lemma}[section]

\newtheorem{property}{Property}[section]
\newtheorem{remark}{Remark}[section]
\newtheorem{definition}{Definition}[section]

\newenvironment{proof}[1][Proof]{\textbf{#1.} }{\hspace{\stretch{1}}\rule{0.5em}{0.5em}}

\usepackage{xspace}

\usepackage{subfigure}

\begin{document}
	\begin{frontmatter}
		\title{Semi-direct method combined with boundary element method for linear elasticity equation in a ring domain}

		\author[bm,lt]{Lionel Ouya Ndjansi*}
		\cortext[cor1]{Corresponding author at: Lionel Ouya Ndjansi}
		\address[bm]{Department of Operational Research, Statistics and Econometrics, University of Ebolowa, Ebolowa, Cameroon.}
		\ead{lndjansiouya@gmail.com}
		\address[lt]{Department of Computer Science and Mathematics, University of Dschang, P.O. Box 67, Dschang, Cameroon.}
		
		\author[lt]{Laurent Tchoualag}
		\ead{laurentthoualag@yahoo.fr}

		\author[jd]{Jean Daniel Mukam}
		\ead{jmukam@math.uni-bielefeld.de}
		\address[jd]{Department of Mathematics and Informatics, School of Mathematics and Natural Sciences, University of Wuppertal, Wuppertal,  Gau\ss strasse 20, 42119 Wuppertal, Germany.}
		
		\author[att,at]{Antoine Tambue}
		\ead{antonio@aims.ac.za}
		\address[att]{Department of Computing Mathematics and Physics,  Western Norway University of Applied Sciences, Inndalsveien 28, 5063 Bergen, Norway.}
		\address[at]{Department of Mathematics $\&$ Applied Mathematics, University of Cape Town, Private Bag, 7701 Rondebosch, Cape Town, South Africa.}

		\begin{abstract}
			This paper presents an efficient numerical approach for solving the two dimensional linear elasticity equation in a ring-shaped domain. The proposed method combines the boundary element method (BEM) with a semi-direct solution strategy based on the conjugate gradient (CG) method and fast Fourier transform (FFT) techniques. A Galerkin discretization based on one-periodic $\mathcal{B}$-splines functions is then employed to approximate the boundary stresses. Particular attention is paid to the efficient evaluation of the stiffness matrix associated with the single layer operator, as well as to the regularization and evaluation of the double layer operator. The resulting linear system exhibits a specific block structure that allows the development of a fast semi-direct strategy that combines explicit matrix inversion with the CG method. Numerical considerations indicate that the proposed scheme yields a significant reduction in computational complexity while preserving optimal accuracy for the approximation of the solution.
		\end{abstract}
		
	\end{frontmatter}
	\section{Introduction}
	The mathematical analysis and numerical simulation of elastic structures play a crucial role in numerous areas of applied sciences and engineering, including structural mechanics, aerospace engineering, geophysics, and materials science. In many practical situations, the mechanical behavior of an elastic body subjected to external forces can be accurately described using the theory of linear elasticity, see, e.g., \cite{Gurtin,Kikuchi,Meyer:1990}. 
	Over the past decades, several numerical techniques have been developed for solving elasticity problems, among which the finite element method (FEM) \cite{Hu,Huang,Yang}, finite volume method (FVM) \cite{Martin,Nordbotten}, and boundary element method (BEM) \cite{Gwinner,Ndjansi,Tchoualag:2023}, are the most widely used. Domain-based methods such as FEM and FVM require the discretization of the entire computational domain, which may become computationally expensive when dealing with large-scale problems or complex geometries. In contrast, BEM offers an attractive alternative since it transforms the governing PDEs into boundary integral equations (BIEs) \cite{Gwinner,Steinbach:2008,Steinbach:2012}, reducing the dimensionality of the problem by one. As a result, only the boundary of the domain needs to be discretized, leading to a significant reduction in the number of unknowns and simplifying the treatment of the domains, see, e.g.,  \cite{NdjansiT2025,Ndjansi,TchoualagL:2025}. 
	Once the boundary integral formulation is established, numerical approximation techniques such as the Galerkin boundary element method (GBEM) can be applied to compute approximate solutions. In many practical engineering applications, the computational domain may exhibit multiply connected geometries. One configuration of particular interest is the annular or ring-shaped domain, which arises naturally in various physical and engineering contexts such as hollow mechanical components, cylindrical shells, underground tunnels, and layered materials. The presence of multiple boundaries introduces additional mathematical and numerical challenges in the formulation and discretization of the corresponding BIEs, see, e.g., \cite{Meyer:1990,TchoualagL:2025}. In particular, the interaction between different boundary components leads to block structures in the resulting system matrices, whose efficient computation and solution require specialized numerical techniques. 
	
	This work develops an efficient computational approach that combines BEM with a semi-direct solution strategy. The proposed method takes advantage of the eigenvalues and eigenfunctions of the boundary integral operators for the Laplace equation and the special structure of the matrices resulting from the discretization. More precisely, BIEs are discretized using GBEM with $\mathcal{B}$-splines as basis functions and a suitable parametrization of the boundary \cite{NdjansiT2025,Rjasanow:1995,Steinbach:2008}. The resulting linear system involves block matrices corresponding to the single layer and double layer boundary integral operators. By exploiting  the circulant structure of these matrices and the discrete Fourier matrices, the stiffness matrix associated with the single layer operator can be computed efficiently and partially inverted analytically. 
	
	The present work extends the circulant / FFT framework developed in \cite{Ndjansi} for elasticity in a disk and \cite{TchoualagL:2025} for Laplace equation in a ring, to the linear elasticity in a ring domain. Comparing with these references, several new results are established. One of the main contributions is the construction of a semi-direct algorithm for solving the resulting linear system. The proposed approach combines the analytical inversion of specific matrix blocks with iterative techniques based on the conjugate gradient method. This hybrid strategy leads to a significant reduction in computational complexity while maintaining high numerical accuracy. In addition, employing fast Fourier transform techniques \cite{Henrici:1979,Steinbach:2012} enables efficient evaluation of the boundary operators, making the method particularly suitable for large-scale discretizations. These results extend the Laplace analysis developed in \cite{TchoualagL:2025} to the elasticity setting. More precisely, the $2\times2$ matrix-valued fundamental solution is decomposed into a logarithmic term and two trigonometric terms, thereby allowing the elasticity single-layer operator to be expressed in terms of three scalar operators, namely $A^0,A^c,A^s$. The operator $A^0$	is of Laplace type, and its eigenvalues can therefore be directly inherited from the analysis in \cite{TchoualagL:2025}. In contrast, $A^c$ and $A^s$	have no direct counterparts in the Laplace formulation and are not diagonal with respect to the Fourier basis. Their matrix entries are instead derived explicitly in closed form, as established in Lemma \ref{lemmamatrice}. A further significant difference from the Laplace case concerns the elasticity double-layer kernel, which exhibits a strong singularity and induces coupling between the two displacement components. To overcome this difficulty, the kernel is regularized by means of the G\"unter derivative, followed by an integration by parts procedure. This reformulation expresses the double-layer operator $K$ in terms of the matrices
	$\mathcal{A}^0,\mathcal{A}^c,\mathcal{A}^s$ together with the Laplace matrices $\bold{V}^\Delta,\bold{K}^\Delta$ introduced in \cite{TchoualagL:2025}. Finally, the resulting Galerkin discretization leads to a $4\mathcal{N}\times4\mathcal{N}$ linear system, reflecting the $2\times2$ coupling between the displacement components on each boundary, as well as the interaction between the two boundaries. By exploiting this block structure, we derive an explicit inverse for the $2\mathcal{N}\times2\mathcal{N}$ ring block, which provides the basis for an efficient semi-direct solution strategy. This approach is specifically designed for the elasticity formulation and has no direct counterpart in the scalar Laplace setting.
	
	This manuscript is structured as follows: In Section \ref{MSMA}, we present the mathematical formulation of the linear elasticity problem in a ring domain and derive the associated boundary integral equations. Section \ref{GalerkinBEM} introduces the Galerkin boundary element discretization using periodic $\mathcal{B}$-splines functions, while Section \ref{ComputationMatrice} is devoted to the efficient computation of the stiffness matrix associated with the single-layer boundary operator. In Section \ref{Evaluationoftheright}, we discuss the regularization and efficient evaluation of the double-layer boundary operator. Section \ref{semi-direct} presents the proposed semi-direct method for solving the resulting linear system and highlights its computational advantages. Section \ref{Numericalexample} provides a numerical example. Here, we present a comparison of the setup and solution times (in seconds) of the linear system using three approaches: first, the conjugate gradient method (CGM); second, the semi-direct method combined with the conjugate gradient method without preconditioning (SDM-CG); and third, the semi-direct method combined with the conjugate gradient method with preconditioning (SDM-CGP). Furthermore, we compute the $L^2$-norm of the error to quantify the accuracy of the approximation and estimate its order of convergence. 
	
	\section{Well-posedness of the problem}\label{MSMA}
	\subsection{classical formulation} \label{PS}
\begin{figure}[h]
		\centering
		\includegraphics[width=0.6\linewidth]{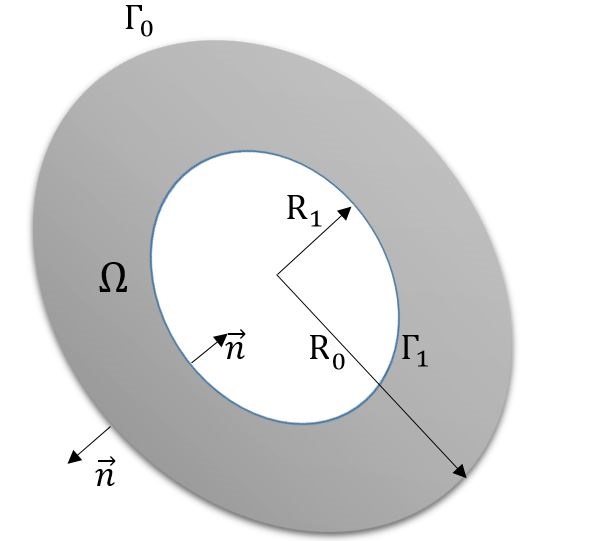}
		\caption{Domain  $\Omega$.}
		\label{figure1}
	\end{figure}

	Let $\Omega_{0}$ be an open and bounded subset of $\mathbb{R}^{2}$ representing a disk centered at the origin with radius $R_0$ and smooth boundary $\Gamma_{0}$. Let $\Omega_{\text{1}}$ be another disc with boundary $\Gamma_1$, radius $R_1$, and  the same center as $\Omega_0$,  such that $R_1<R_0$, hence $\Omega_1\subset\Omega_0$. We denote by $\Omega$ the domain of an elastic body obtained by removing $\Omega_1$ from $\Omega_0$. Therefore, $\Omega$ is an annular (ring-shaped) domain defined by $\bar{\Omega}=(\Omega_{0}\backslash\Omega_\text{1})\cup\Gamma$, (see   Figure \ref{figure1}), where 
	$\Gamma=\Gamma_0\cup\Gamma_{\text{1}}$ with $\Gamma_0\cap\Gamma_{\text{1}}=\emptyset$. 
	
	We seek the displacement field $\boldsymbol{\Phi}:\Omega\longrightarrow\mathbb{R}^2$ assuming a linear, isotropic, homogeneous and reversible material. According to Hooke's law, the problem reads:
	\begin{equation}
	-\mu\Delta\boldsymbol{\Phi}(\tilde{x})-(\lambda + \mu)\bold{\text{grad div }}\boldsymbol{\Phi}(\tilde{x})=0 \quad \text{for} \ \tilde{x}\in \Omega \quad \text{and } \gamma_{0}^{int}\boldsymbol{\Phi}=\boldsymbol{g} \text{ on } \Gamma.  \label{Dirichlet}
	\end{equation}
	Here, $\Delta$ denotes the Laplacian operator, while $\lambda>2\mu/3$ and $\mu>0$ are the Lamé constants defined by
	\begin{equation}\label{2}
	\lambda=\frac{E\nu}{(1+\nu)(1-2\nu)} \text{ ~ and ~ } 	\mu=\frac{E}{2(1+\nu)} .
	\end{equation}
	The parameters $E>0$ and $\nu\in (0, 1/2)$ represent the Young's modulus and the Poisson ratio of the material, respectively. 
	
	The operator $\gamma_{0}^{int}$ denotes the interior Dirichlet trace operator on the boundary $\Gamma$, that is, for $x\in\Gamma$
	$$\gamma_{0}^{int}\boldsymbol{\Phi}(x)=\lim\limits_{\tilde{x}\longrightarrow x}\boldsymbol{\Phi}(\tilde{x}) \ \ \text{for } \ \tilde{x}\in\Omega.$$ 
	On the boundary $\Gamma$, the Dirichlet boundary condition is prescribed by:
	\begin{equation}\label{data}
	\boldsymbol{g}(x) =
	\left\{
	\begin{array}{lllll}
	\boldsymbol{g}^{0}(x)&  \text{if } x\in\Gamma_{0}, \\
	\boldsymbol{g}^{1}(x)&  \text{if } x\in\Gamma_{1}
	\end{array}\right.
	\end{equation}
	The solution $\boldsymbol{\Phi}$ of Eq. \eqref{Dirichlet} can be represented through the Somigliana formula \cite{Gwinner,Ndjansi,TchoualagL:2025}
	\begin{equation}
	\label{RepresentFormula1}
	\boldsymbol{\Phi}(\tilde{x})=\int_{\Gamma}\boldsymbol{G}^*(\tilde{x},y)\gamma_{1,y}^{int}\boldsymbol{\Phi}(y)ds_y - \int_{\Gamma} \big[\gamma_{1,y}^{int}\boldsymbol{G}^*(\tilde{x},y)\big]^\top \gamma_{0}^{int}\boldsymbol{\Phi}(y)ds_y,\quad \tilde{x}\in\Omega,
	\end{equation}
	where 
	\begin{equation}\label{boundarystress}
	\gamma_{1,y}^{int}\boldsymbol{\Phi}(y)=\big(\gamma_{0}^{int}\sigma(\boldsymbol{\Phi})\big)(y)\boldsymbol{n}(y)
	:= \lambda \text{div}_{y} (\boldsymbol{\Phi}) \boldsymbol{n}(y) + 2\mu\frac{\partial}{\boldsymbol{n}_{y}}\boldsymbol{\Phi}(y) + \mu \boldsymbol{n}(y) \times \text{curl}_{y}\boldsymbol{\Phi}(y)
	\end{equation}
	with
	\begin{equation}\label{curlin}
	\displaystyle \boldsymbol{n}(y) \times \text{curl}_{y}\big((\text{w}_1,\text{w}_2)^{\top}\big)=\left(n_{2} \frac{\partial \text{w}_{2}}{\partial y_{1}} - n_{2}\frac{\partial \text{w}_{1}}{\partial y_{2}}, n_{1}\frac{\partial \text{w}_{1}}{\partial y_{2}}- n_{1}\frac{\partial \text{w}_{2}}{\partial y_{1}}\right)^{\top}.
	\end{equation}
	Here, $\boldsymbol{n}$ is the outward unit normal to the boundary $\Gamma$, which satisfies $\boldsymbol{n}_{|_{\Gamma_{1}}}=-\boldsymbol{n}_{|_{\Gamma_{0}}}$.
	Moreover, $\boldsymbol{G}^*$ is the fundamental solution of the two-dimensional linear elasticity equation, given by:
	\begin{equation*}
	\boldsymbol{G}^*=\begin{pmatrix}
	G^*_{11}& & G^*_{12} \\ 
	G^*_{21}& & G^*_{22}
	\end{pmatrix},
	\end{equation*}
	where  
	\begin{equation}\label{fondamentalsolu}
	\left\{
	\begin{array}{rll}
	G^*_{1 1}(\tilde{x},y)&=& \alpha \ln\vert \tilde{x}-y \vert + \beta\dfrac{(\tilde{x}_1-y_1)^2}{\vert \tilde{x}-y \vert^2}, \\
	G^*_{1 2}(\tilde{x},y) &= &G^*_{2 1}(\tilde{x},y)= \beta \dfrac{(\tilde{x}_1-y_1)(\tilde{x}_2-y_2)}{\vert \tilde{x}-y \vert^2}, \\
	G^*_{2 2}(\tilde{x},y) &= & \alpha \ln\vert \tilde{x}-y \vert + \beta\dfrac{(\tilde{x}_2-y_2)^2}{\vert \tilde{x}-y \vert^2},
	\end{array}
	\right.  
	\end{equation}
	with 
	\begin{align*}
	\alpha=-\frac{1}{4 \pi} \frac{1}{\mu} \frac{\lambda +3 \mu}{\lambda+ 2 \mu}, \quad  \beta= -  \alpha \frac{ \lambda+\mu}{\lambda+ 3 \mu},
	\end{align*}
	By using the decomposition of the boundary $\Gamma$, the solution of Eq. \eqref{Dirichlet}, given by the Somigliana representation \eqref{RepresentFormula1}, can be rewritten as 
	\begin{multline}
	\label{RepresentFormula2}
	\boldsymbol{\Phi}(\tilde{x})=\int_{\Gamma_{0}}\boldsymbol{G}^*(\tilde{x},y)\gamma_{1,y}^{int}\boldsymbol{\Phi}(y)ds_y - \int_{\Gamma_{0}} \big[\gamma_{1,y}^{int}\boldsymbol{G}^*(\tilde{x},y)\big]^\top \gamma_{0}^{int}\boldsymbol{\Phi}(y)ds_y+\int_{\Gamma_{1}}\boldsymbol{G}^*(\tilde{x},y)\gamma_{1,y}^{int}\boldsymbol{\Phi}(y)ds_y  \\ 
	- \int_{\Gamma_{1}} \big[\gamma_{1,y}^{int}\boldsymbol{G}^*(\tilde{x},y)\big]^\top\gamma_{0}^{int} \boldsymbol{\Phi}(y)ds_y.
	\end{multline}
	
	\subsection{Boundary integral equations} \label{BIO}	
	According to Eq. \eqref{RepresentFormula2}, we remark that the solution $\boldsymbol{\Phi}$ in the domain $\Omega$  is completely determined once the Cauchy data $\big[\gamma_{0}^{int}\boldsymbol{\Phi},\gamma_{1}^{int}\boldsymbol{\Phi}\big]_{|\Gamma_{0}}$, $\big[\gamma_{0}^{int}\boldsymbol{\Phi},\gamma_{1}^{int}\boldsymbol{\Phi}\big]_{|\Gamma_{1}}$ are known. Unfortunately, only the Dirichlet data $\gamma_{0}^{int}\boldsymbol{\Phi}=\boldsymbol{g}$ is specified on the boundary  $\Gamma$. Therefore, it is necessary to determine the unknown normal stress $\gamma_{1}^{int}\boldsymbol{\Phi}=\sigma(\boldsymbol{\Phi})\boldsymbol{n}$ on the boundary $\Gamma$.
	
	Following the approach proposed in \cite{NdjansiT2025,Ndjansi,TchoualagL:2025}, the Dirichlet trace operator is applied to representation formula \eqref{RepresentFormula2} by taking the limit as $\Omega\ni\tilde{x}\to x\in\Gamma_{0}$, which leads to a boundary integral equation
	\begin{multline}\label{traceGamma0}
	\gamma_{0}^{int}\boldsymbol{\Phi}_{|\Gamma_{0}}(x)=V_{\Gamma_0\Gamma_0}\gamma_{1}^{int}\boldsymbol{\Phi}_{|\Gamma_{0}}(x) + \bigg(\dfrac{1}{2}I - K_{\Gamma_0\Gamma_0}\bigg)\gamma_{0}^{int}\boldsymbol{\Phi}_{|\Gamma_{0}}(x) \\ + V_{\Gamma_1\Gamma_0}\gamma_{1}^{int}\boldsymbol{\Phi}_{|\Gamma_{1}}(x) - K_{\Gamma_1\Gamma_0}\gamma_{0}^{int}\boldsymbol{\Phi}_{|\Gamma_{1}}(x).
	\end{multline}
	Similarly, by applying the Dirichlet trace operator to \eqref{RepresentFormula2} and using the limit as $\Omega\ni\tilde{x}\to x\in\Gamma_{1}$ we obtain 
	\begin{multline}\label{traceGamma1}
	\gamma_{0}^{int}\boldsymbol{\Phi}_{|\Gamma_{1}}(x)=V_{\Gamma_0\Gamma_1}\gamma_{1}^{int}\boldsymbol{\Phi}_{|\Gamma_{0}}(x) - K_{\Gamma_0\Gamma_1}\gamma_{0}^{int}\boldsymbol{\Phi}_{|\Gamma_{0}}(x)\\ + V_{\Gamma_1\Gamma_1}\gamma_{1}^{int}\boldsymbol{\Phi}_{|\Gamma_{1}}(x) + \bigg(\dfrac{1}{2}I-K_{\Gamma_1\Gamma_1}\bigg)\gamma_{0}^{int}\boldsymbol{\Phi}_{|\Gamma_{1}}(x).
	\end{multline}
	Since the variables are of two-dimensional type, we use the following notation to define the Sobolev space $\boldsymbol{H}^{\theta}(\Gamma):=H^{\theta}(\Gamma)\times H^{\theta}(\Gamma)$ for all $\theta\in \mathbb{R}$. Similarly we define the spaces $\boldsymbol{L}^{2}(\Gamma)$ such that we have $\gamma_{0}^{int}: \boldsymbol{H}^{1}(\Omega)\to \boldsymbol{H}^{1/2}(\Gamma)$ and $\gamma_{1}^{int}: \boldsymbol{H}^{1}(\Omega)\to \boldsymbol{H}^{-1/2}(\Gamma)$. 
	Furthermore, the boundary operators $V_{\Gamma_\ell\Gamma_m}: \boldsymbol{H}^{-1/2}(\Gamma_{\ell})\longrightarrow \boldsymbol{H}^{1/2}(\Gamma_{m})$ and $K_{\Gamma_\ell\Gamma_m}: \boldsymbol{H}^{1/2}(\Gamma_\ell)\longrightarrow \boldsymbol{H}^{1/2}(\Gamma_m)$, are defined as follows:
	\begin{align}
	\big(V_{\Gamma_\ell\Gamma_m} \gamma_{1}^{int}\boldsymbol{\Phi}_{|\Gamma_{\ell}}\big)(x)&=\int_{\Gamma_{\ell}} \boldsymbol{G}^*(x,y) \gamma_{1}^{int}\boldsymbol{\Phi}_{|\Gamma_{\ell}}(y)ds_y, \label{operatorV} \\ 
	\big(K_{\Gamma_\ell\Gamma_m} \gamma_{0}^{int}\boldsymbol{\Phi}_{|\Gamma_{\ell}}\big)(x)&=\int_{\Gamma_{\ell}}\big[\gamma_{1,y}^{int}\boldsymbol{G}^*(x,y)\big]^\top\gamma_{0}^{int}\boldsymbol{\Phi}_{|\Gamma_{\ell}}(y)ds_y, \label{operatorK}
	\end{align}
	for all $x\in\Gamma_{m}$ and $y\in\Gamma_{\ell}$, $\ell,m=0,1$.
	From the equations \eqref{traceGamma0}-\eqref{traceGamma1}, we derive the system of boundary integral equations, which can be expressed in matrix form as: 
	\begin{equation}\label{BoundEqMatrix1}
	\begin{pmatrix}
	V_{\Gamma_0\Gamma_0}&& V_{\Gamma_1\Gamma_0} \\ 
	V_{\Gamma_0\Gamma_1}& & V_{\Gamma_1\Gamma_1}
	\end{pmatrix}
	\begin{pmatrix}
	\gamma_{1}^{int}\boldsymbol{\Phi}_{|\Gamma_{0}}(x)\\ 
	\gamma_{1}^{int}\boldsymbol{\Phi}_{|\Gamma_{1}}(x)
	\end{pmatrix}
	=
	\begin{pmatrix}
	\dfrac{1}{2}I+K_{\Gamma_0\Gamma_0}&& K_{\Gamma_1\Gamma_0} \\ 
	K_{\Gamma_0\Gamma_1}& & \dfrac{1}{2}I+K_{\Gamma_1\Gamma_1}
	\end{pmatrix}
	\begin{pmatrix}
	\gamma_{0}^{int}\boldsymbol{\Phi}_{|\Gamma_{0}}(x)\\ 
	\gamma_{0}^{int}\boldsymbol{\Phi}_{|\Gamma_{1}}(x)
	\end{pmatrix}.
	\end{equation}
	
	For clarity of the presentation, we introduce the notations $\boldsymbol{t}^0=\gamma_{1}^{int}\boldsymbol{\Phi}_{|_{\Gamma_0}}$ and $\boldsymbol{t}^1=\gamma_{1}^{int}\boldsymbol{\Phi}_{|_{\Gamma_1}}$. In the same way, we adopt the following notations:
	\begin{eqnarray} \label{Operators1}
	\boldsymbol{V}=\begin{pmatrix}
	V_{\Gamma_0\Gamma_0}&& V_{\Gamma_1\Gamma_0} \\ 
	V_{\Gamma_0\Gamma_1}& & V_{\Gamma_1\Gamma_1}
	\end{pmatrix} \text{ and }
	\  \boldsymbol{K}=
	\begin{pmatrix}
	\dfrac{1}{2}I+K_{\Gamma_0\Gamma_0}&& K_{\Gamma_1\Gamma_0} \\ 
	K_{\Gamma_0\Gamma_1}& & \dfrac{1}{2}I+K_{\Gamma_1\Gamma_1}
	\end{pmatrix}.
	\end{eqnarray}
	By using the above results and setting $\boldsymbol{g}=(\boldsymbol{g}^{0},\boldsymbol{g}^{1})^{\top}$ and  $\boldsymbol{t}=(\boldsymbol{t}^0,\boldsymbol{t}^1)^{\top}$, the boundary integral formulation \eqref{BoundEqMatrix1} can be written equivalently as:
	\begin{equation}\label{BoundIntEq1}
	\boldsymbol{V}\boldsymbol{t}=\boldsymbol{K}\boldsymbol{g} \quad \text{on } \Gamma.
	\end{equation} 
	Therefore, the variational formulation of Eq. \eqref{BoundIntEq1} is to find the unknown boundary stress  $\boldsymbol{t}=(\boldsymbol{t}^0,\boldsymbol{t}^1)^\top\in \boldsymbol{H}^{-1/2} (\Gamma_{0})\times \boldsymbol{H}^{-1/2} (\Gamma_{1})$ for which there holds
	\begin{equation}
	\label{Variaformulation}
	\langle \boldsymbol{V}\boldsymbol{t}, \boldsymbol{w}\rangle_{\Gamma}=\langle \boldsymbol{K}\boldsymbol{g}, \boldsymbol{w}\rangle_{\Gamma} \text{ ~~ for } \boldsymbol{w}\in \boldsymbol{H}^{-1/2} (\Gamma_{0})\times \boldsymbol{H}^{-1/2} (\Gamma_{1}).
	\end{equation} 
	\vspace{-1cm}
	\begin{lemma}\cite{Ndjansi,Steinbach:2008}
		\label{EllipVmathLemma}
		The single layer operator $\boldsymbol{V}$ and the double layer operator $\boldsymbol{K}$ are bounded. In addition, assuming that the size of the domain, diam$(\Omega)$  is sufficiently small,  $\boldsymbol{V}$ is self-adjoint and $\boldsymbol{H}^{-1/2} (\Gamma_{0})\times \boldsymbol{H}^{-1/2} (\Gamma_{1})$-elliptic, i.e., there exists a constant $c>0$ such that
		\begin{equation}\label{Vellipticity}
		\langle \boldsymbol{V} \boldsymbol{w}  ,  \boldsymbol{w}\rangle_{\Gamma}\geq c\|\boldsymbol{w}\|^2_{\boldsymbol{H}^{-1/2} (\Gamma_{0})\times \boldsymbol{H}^{-1/2} (\Gamma_{1})}  \quad \text{for all }\boldsymbol{w}\in \boldsymbol{H}^{-1/2} (\Gamma_{0})\times \boldsymbol{H}^{-1/2} (\Gamma_{1}).
		\end{equation}
	\end{lemma}
	From Lemma \ref{EllipVmathLemma}, we deduce the existence of unique solution of Eq. \eqref{Variaformulation} via Lax-Milgram lemma. Since the boundary of the domain is not a connected set, the computation of an approximate solution on this domain is not an easy task. For this, an appropriate mesh for the domain, and utilization of the $\mathcal{B}$-splines as basic functions for linear interpolation of the solution will be an essential element. 
	In the next section, we propose an efficient and accurate method for evaluating the approximate solution of the variational formulation \eqref{Variaformulation}.

	\section{BEM and Galerkin formulation}\label{GalerkinBEM}
	This section describes the Galerkin boundary element method for solving numerically the formulation \eqref{Variaformulation}, employing one-periodic $\mathcal{B}$-splines functions of order $r\in\mathbb{N}$. Since $\bar{\Gamma}=\bar{\Gamma}_{0}\cup\bar{\Gamma}_\text{1}$, then for each sub-part $\Gamma_\ell$, $\ell=0,1$, we use the one-periodic parametrization  
	\begin{equation}\label{parametrization}
	\Gamma_\ell=\{x\in \mathbb{R}^2: x(\xi^\ell)=R_\ell\big( \cos(2\pi \xi^\ell), \sin(2\pi \xi^\ell) \big)^\top, ~ 0\leq \xi^\ell<1\}.
	\end{equation}
	Next, we split the corresponding interval $[0,1)$ into $\mathcal{N}$ sub-intervals of uniform element size $h=1/\mathcal{N}$, yielding
	\begin{equation*}
	[0,1)=\cup_{j=1}^{\mathcal{N}}\mathcal{I}_j^\ell
	\end{equation*}  
	where $\mathcal{I}_j^\ell=[\xi_j^\ell,\xi_{j+1}^\ell)$ with $\xi_j^\ell=(j-1)h$ for $j=1,\cdots,\mathcal{N}$. 
	
	\begin{definition}
		\label{BSplineDef}
		Let us consider the parametrization of $\Gamma_{\ell}$ as defined in \eqref{parametrization}. The $\mathcal{N}$-dimensional subspace of one-periodic functions is then defined as
		\begin{eqnarray}
		\mathbb{S}_{\mathcal{N}}^{r} = \text{Span} \big( \psi^{(r)}_1 (\xi),...,\psi^{(r)}_\mathcal{N} (\xi) \big),\quad \text{for }\xi\in[0,1) \ \text{ and } \ \mathcal{N}\in\mathbb{N},
		\end{eqnarray}	 
		where $ \psi^{(r)}_j (\xi)$ with $ j = 1,...,\mathcal{N}$ denote the $\mathcal{B}$-splines of order $r$.
	\end{definition}
	\begin{property} The periodic $\mathcal{B}$-splines of order $r$ satisfy the recursive formulae:
		\begin{equation}\label{Phi0}
		\psi^{(0)}_1 (\xi) =
		\left\{
		\begin{array}{lllll}
		1& \quad -h/2 \leq \xi < h/2,\\
		0&  \quad -1/2 \leq \xi < -h/2, \quad h/2 \leq \xi < 1/2,
		\end{array}\right.
		\end{equation}
		\begin{equation}\label{Phi1}
		\psi^{(r)}_1 (\xi) = \frac{1}{h} \int_{-1/2}^{1/2} \psi^{(r -1)}_1 (\eta) \psi^{(0)}_1 (\xi - \eta) d \eta
		\quad \text{for} \hspace{.15cm} r = 1,2,...,
		\end{equation}
		and
		$\displaystyle\psi^{(r)}_j (\eta) = \psi^{(r)}_1 \big(\eta - (j-1)h\big) \hspace{.1cm} \text{ for } \hspace{.1cm} j=1,2,...,\mathcal{N}, \quad
		\psi^{(r)}_j (\eta + n) =  \psi^{(r)}_j (\eta) \hspace{.1cm} \text{ for } \hspace{.1cm} n \in \mathbb{Z}.$
		
		Moreover, the basis functions  $\psi^{(r)}_{j}$ admit the following Fourier series representation 
		\begin{equation}
		\psi^{(r)}_{j} (\eta) = \sum_{k \in \mathbb{Z}} c^{r}_{j} (k) exp(i 2 \pi k \eta), \quad j= 1,...,\mathcal{N},\quad r=0,1,..., \label{PhiFourier}
		\end{equation}
		with the Fourier coefficients $c^{r}_{j} (k)$ given  by (see, e.g., \cite{Rjasanow:1995}):
		\begin{eqnarray*}
			\displaystyle c^{r}_{j} (k) = c^{r}_{1} (k) exp[-i 2 \pi k (j-1) h] \quad \text{for} \hspace{.15cm} j = 1,...,\mathcal{N},\quad k \in \mathbb{Z},
		\end{eqnarray*}
		where
		\begin{equation}\label{CoefC}
		c^{r}_{1} (k) =
		\left\{
		\begin{array}{lllll}
		h& \quad \text{if} \quad k = 0,\\
		\displaystyle{\frac{\sin^{r + 1} (\pi k h)}{h^{r} (\pi k)^{r + 1}}}&  \quad \text{if} \quad k \neq 0,
		\end{array}\right. .
		\end{equation}
	\end{property}
	
	To define the discrete formulation of the problem \eqref{Variaformulation}, we first construct the discrete Sobolev space:
	$$\mathbb{S}_{\mathcal{N}}^{r,\theta}(\Gamma_{\ell})=\bigg(\mathbb{S}_{\mathcal{N}}^{r}\cap H^{\theta}(\Gamma_{\ell})\bigg)\times \bigg(\mathbb{S}_{\mathcal{N}}^{r}\cap H^{\theta}(\Gamma_{\ell})\bigg) \quad \text{for } \ \theta\in\mathbb{R}, \quad r=0,1,\cdots$$
	
	Next, the Galerkin formulation of the problem \eqref{Variaformulation} seeks to find
	\begin{equation}
	\label{Approxg1}
	\boldsymbol{t}_h(x)
	=\begin{pmatrix}
	\boldsymbol{t}_{h}^0 (x)\\
	\boldsymbol{t}_{h}^1 (x)
	\end{pmatrix}=\begin{pmatrix}
	t_{1,h}^0 (x)\\
	t_{2,h}^0 (x)\\
	t_{1,h}^1 (x)\\
	t_{2,h}^1 (x)
	\end{pmatrix}=\sum_{j=1}^{\mathcal{N}}\begin{pmatrix}
	t_{1,j}^0 (x)\\
	t_{2,j}^0 (x)\\
	t_{1,j}^1 (x)\\
	t_{2,j}^1 (x)
	\end{pmatrix}\psi^{(0)}_{j}(x) \in \mathbb{S}_{\mathcal{N}}^{0,-1/2}(\Gamma_{0})\times \mathbb{S}_{\mathcal{N}}^{0,-1/2}(\Gamma_{1})
	\end{equation}
	such that 
	\begin{equation}
	\label{DiscreteVariaformulation}
	\langle \boldsymbol{Vt}_h, \boldsymbol{w}_h\rangle_{\Gamma}=\langle \boldsymbol{Kg}, \boldsymbol{w}_h\rangle_{\Gamma} \quad \text{for all } \boldsymbol{w}_h\in \mathbb{S}_{\mathcal{N}}^{0,-1/2}(\Gamma_{0})\times \mathbb{S}_{\mathcal{N}}^{0,-1/2}(\Gamma_{1}).
	\end{equation} 
	The unique solvability of the formulation \eqref{DiscreteVariaformulation} derive from Lemma \ref{EllipVmathLemma} according to the properties of boundary operators $\boldsymbol{V}$ and $\boldsymbol{K}$. In addition, we have the error estimate (see, e.g., \cite{TchoualagL:2025,Steinbach:2008}):
	\begin{equation}\label{error1}
	\|\boldsymbol{t}-\boldsymbol{t}_h \|_{\boldsymbol{H}^{-1/2}(\Gamma_0)\times \boldsymbol{H}^{-1/2}(\Gamma_1)}\leq ch^{3/2}|\boldsymbol{t}|_{\boldsymbol{H}^{1}_\text{pw}(\Gamma_0)\times \boldsymbol{H}^{1}_\text{pw}(\Gamma_1)}
	\end{equation}
	and 
	\begin{equation}\label{error2}
	\|\boldsymbol{t}-\boldsymbol{t}_h \|_{\boldsymbol{L}^{2}(\Gamma_0)\times \boldsymbol{L}^{2}(\Gamma_1)}\leq ch^{1}|\boldsymbol{t}|_{\boldsymbol{H}^{1}_\text{pw}(\Gamma_0)\times \boldsymbol{H}^{1}_\text{pw}(\Gamma_1)}
	\end{equation}
	for $\boldsymbol{t}\in \boldsymbol{H}^{1}_\text{pw}(\Gamma_0)\times \boldsymbol{H}^{1}_\text{pw}(\Gamma_1)$, where
	$$ \displaystyle \boldsymbol{H}^{1}_\text{pw}(\Gamma_\ell)=\Big\{\boldsymbol{v}\in \boldsymbol{L}^2(\Gamma_\ell):\ \boldsymbol{v}_{|\mathcal{I}_j^\ell} \in \boldsymbol{H}^1\big(\mathcal{I}_j^\ell\big),\ j=1,\dots,N\Big\}.$$ 
	
	The Galerkin formulation \eqref{DiscreteVariaformulation} is equivalent to the following system of linear equations:
	\begin{equation}\label{algebraic}
	\bold{V}_h\bold{t}_h=\bold{K}_h\bold{g}_{h}
	\end{equation}
	where $\bold{t}_h\in\mathbb{R}^{4\mathcal{N}}$ is the unknown vector to be determined, $\bold{V}_h$ represents the stiffness matrix of the discrete single layer operator and $\bold{K}_h$  is the matrix of the discrete double layer operator.  
	We then observe that, the fast resolution of the linear system \eqref{algebraic} depend to the efficient and accurate evaluation of the matrix $\bold{V}_h$ as well as his right hand side  $\bold{K}\bold{g}_h$. 
	
	\section{Computation of the Stiffness matrix $\bold{V}_h$}\label{ComputationMatrice}
	In this section, the parametrization \eqref{parametrization} of the boundary is used for the evaluation of the boundary integral operators \eqref{operatorV} and the single layer operator $\bold{V}$ given in \eqref{Operators1} at Section \ref{BIO}. This efficient evaluation will be crucial in obtaining the matrices of the discrete boundary integral operators in the boundary element discretization. 
	\subsection{Efficient evaluation of the single layer operator}
	Firstly, for all $x\in\Gamma_{m}$ and $y\in\Gamma_{\ell}$, with $\ell,m=0,1$, it is easy to rewrite the fundamental solution \eqref{fondamentalsolu} as follows
	\begin{equation}\label{fondamentalsolutiondecomposition}
	\left\{
	\begin{array}{rll}
	G^*_{1 1}(x,y)&=& \big(\alpha \ln\vert x-y \vert + \dfrac{\beta}{2}\big) + \dfrac{\beta}{2}\dfrac{(x_1-y_1)^2 - (x_2-y_2)^2}{\vert x-y \vert^2}, \\
	G^*_{1 2}(x,y) &= &G^*_{2 1}(x,y)= \beta \dfrac{(x_1-y_1)(x_2-y_2)}{\vert x-y \vert^2}, \\
	G^*_{2 2}(x,y) &= & \big( \alpha \ln\vert x-y \vert + \dfrac{\beta}{2} \big) - \dfrac{\beta}{2}\dfrac{(x_1-y_1)^2 - (x_2-y_2)^2}{\vert x-y \vert^2}.
	\end{array}
	\right.  
	\end{equation}
	Next, by using the decomposition \eqref{fondamentalsolutiondecomposition} and the parametrization \eqref{parametrization} with
	\begin{equation}\label{parametrization2}
	x(\xi)=R_m\big( \cos(2\pi \xi), \sin(2\pi \xi) \big)^\top \text{ and } y(\eta)=R_\ell\big( \cos(2\pi \eta), \sin(2\pi \eta) \big)^\top, ~ 0\leq \xi, \eta<1,
	\end{equation}
	we observe that the single layer operators $V_{\Gamma_{\ell}\Gamma_{m}}$ defined in \eqref{operatorV} can be expressed in matrix form as 
	\begin{equation}\label{operatorV1}
	V_{\Gamma_{\ell}\Gamma_{m}}=\begin{pmatrix}
	A_{\Gamma_{\ell}\Gamma_{m}}^{0} + A_{\Gamma_{\ell}\Gamma_{m}}^{c}& & A_{\Gamma_{\ell}\Gamma_{m}}^{s} \\ 
	A_{\Gamma_{\ell}\Gamma_{m}}^{s} & & A_{\Gamma_{\ell}\Gamma_{m}}^{0}-A_{\Gamma_{\ell}\Gamma_{m}}^{c}
	\end{pmatrix} \quad \text{for }\ell,m=0,1,
	\end{equation} 
	where the boundary integral operators $A_{\Gamma_{\ell}\Gamma_{m}}^{0}$, $A_{\Gamma_{\ell}\Gamma_{m}}^{c}$ and $A_{\Gamma_{\ell}\Gamma_{m}}^{s}$ satisfy
	\begin{align}
	A^0_{\Gamma_{\ell}\Gamma_{m}}\text{v}(\xi) &= \pi R_\ell \int_0^1 \bigg[ \alpha\ln \big(R_\ell^2+R_m^2-2R_\ell R_m \cos 2\pi(\xi-\eta)\big)+\beta\bigg] \ \text{v}(\eta) \ d\eta , \notag \\
	A^c_{\Gamma_{\ell}\Gamma_{m}}\text{v}(\xi) &= \pi R_\ell \beta \int_0^1 \dfrac{R_\ell^2\cos 4\pi\eta + R_m^2 \cos 4\pi \xi -2R_\ell R_m \cos 2\pi(\xi+\eta)}{R_\ell^2+R_m^2-2R_\ell R_m\cos 2\pi(\xi-\eta)} \text{v}(\eta) \, d\eta, \label{simplifieroperators1}\\
	A^s_{\Gamma_{\ell}\Gamma_{m}}\text{v}(\xi) &= \pi R_\ell \beta \int_0^1 \dfrac{R_\ell^2\sin 4\pi\eta+R_m^2 \sin 4\pi \xi-2R_\ell R_m \sin 2\pi(\xi+\eta)}{R_\ell^2+R_m^2-2R_\ell R_m\cos 2\pi(\xi-\eta)} \text{v}(\eta) \, d\eta.\notag
	\end{align}
	In the particular case of $\ell=m$, these operators can be simplified as follows 
	\begin{align}
	A^0_{\Gamma_{\ell}\Gamma_{\ell}}\text{v}(\xi)& = 2\pi R_\ell\int_{0}^{1}\big[\alpha\ln\big(2R_\ell|\sin\pi(\xi-\eta)| +\dfrac{\beta}{2}\big)\big] \text{v}(\eta) \ d\eta, \notag \\
	A^c_{\Gamma_{\ell}\Gamma_{\ell}}\text{v}(\xi)& =- \pi R_\ell\beta \int_{0}^{1}\cos[2\pi(\xi+\eta)] \text{v}(\eta) \ d\eta , \label{simplifieroperators2} \\
	A^s_{\Gamma_{\ell}\Gamma_{\ell}}\text{v}(\xi)&= -\pi R_\ell\beta \int_{0}^{1}\sin[2\pi(\xi+\eta)] \text{v}(\eta) \ d\eta. \notag 
	\end{align}
	\begin{lemma}\label{lemmaeigeinvalue}
		Let $\Gamma_\ell$ for $\ell=0,1$ be given as in \eqref{parametrization}. The Fourier functions
		\begin{equation*}
		\text{v}_k (\xi) = \exp(i 2 k \pi  \xi) \quad \forall \xi \in [0,1) \text{ and } \hspace{.15cm} k \in \mathbb{Z},
		\end{equation*}
		are eigenfunctions of the operators $ A^0_{\Gamma_\ell\Gamma_\ell}$ and $ A^0_{\Gamma_\ell\Gamma_m}$ for $\ell,m=0,1$ and $\ell\neq m$, associated with the eigenvalues
		\begin{align*}
		\lambda^k_{A^0_{\Gamma_\ell\Gamma_\ell}} 	\hspace{-.4cm}&=&	\hspace{-.3cm}
		\left\{
		\begin{array}{lllll}
		2\pi  R_\ell \big(\alpha\ln(R_\ell) + \dfrac{\beta}{2} \big) &  \text{if}\hspace{.2cm} k=0,\\
		-\pi\alpha \dfrac{R_\ell}{|k|}   &	\text{if} \hspace{.2cm} k \neq 0,
		\end{array}\right.
		\quad
		\lambda^k_{A^0_{\Gamma_\ell\Gamma_m}} 	\hspace{-.4cm}&=&	\hspace{-.3cm}
		\left\{
		\begin{array}{lllll}
		2\pi  R_\ell \big(\alpha\ln(R_0) + \dfrac{\beta}{2} \big) &  \text{if}\hspace{.2cm} k=0,\\
		-\pi\alpha \dfrac{R_\ell}{|k|}\bigg(\dfrac{R_1}{R_0}\bigg)^{|k|}   &	\text{if} \hspace{.2cm} k \neq 0.
		\end{array}\right.
		\end{align*}
	\end{lemma}
	\begin{proof} Indeed, for $\text{v}_k (\xi) = \exp(i 2 k \pi  \xi)$, it is easy to demonstrate that 
		$$A^0_{\Gamma_{\ell}\Gamma_{\ell}}\text{v}_k(\xi) = \lambda^k_{A^0_{\Gamma_\ell\Gamma_\ell}}\text{v}_k(\xi)\quad\text{and}\quad A^0_{\Gamma_{\ell}\Gamma_{m}}\text{v}_k(\xi) = \lambda^k_{A^0_{\Gamma_\ell\Gamma_m}}\text{v}_k(\xi),$$
		for $\ell,m=0,1$ and $\ell\neq m$, with  
		\begin{equation}\label{proof1}
		\lambda^k_{A^0_{\Gamma_\ell\Gamma_\ell}}=-2\pi \alpha \lambda^k_{V^\Delta_{\Gamma_\ell\Gamma_\ell}} -2 \pi R_\ell\beta\lambda^k_{K^\Delta_{\Gamma_\ell\Gamma_\ell}} \quad \text{and}\quad \lambda^k_{A^0_{\Gamma_\ell\Gamma_m}}=-2\pi \alpha \lambda^k_{V^\Delta_{\Gamma_\ell\Gamma_m}} -2 \pi R_\ell\beta\lambda^k_{K^\Delta_{\Gamma_\ell\Gamma_\ell}},
		\end{equation}
		where $\lambda^k_{V^\Delta_{\Gamma_\ell\Gamma_\ell}}$, $\lambda^k_{V^\Delta_{\Gamma_\ell\Gamma_m}}$ and $\lambda^k_{K^\Delta_{\Gamma_\ell\Gamma_\ell}}$ are the eigenvalues of the single layer and the double layer operators for Laplace equation in a ring domain, given in \cite[lemma 3.1 and 3.2]{TchoualagL:2025} by 
		\begin{align*}
		\lambda_{V_{\Gamma_\ell\Gamma_\ell}^\Delta}^k =
		\left\{
		\begin{array}{lllll}
		- R_\ell \ln R_\ell & \quad \text{if} \quad k = 0\\
		\displaystyle{\frac{R_\ell}{2 \vert k \vert}}&  \quad \text{if} \quad k \neq 0
		\end{array}\right.,
		\quad \lambda_{V_{\Gamma_\ell\Gamma_m}^\Delta}^k=
		\left\{
		\begin{array}{lllll}
		- R_\ell \ln R_0 & \quad \text{if} \quad k=0\\
		\frac{R_\ell}{2|k|}\big(\frac{R_1}{R_0} \big)^{|k|} &  \quad \text{if} \quad k\neq 0
		\end{array}\right.\\
		\text{and} \quad \lambda_{K_{\Gamma_\ell\Gamma_\ell}^\Delta}^k =
		\left\{
		\begin{array}{lllll} - \dfrac{1}{2} & \quad \text{if} \quad k=0\\
		0 &  \quad \text{if} \quad k\neq 0.
		\end{array}\right. \qquad\qquad\qquad\qquad
		\end{align*}
		Substituting the above results into the equations of \eqref{proof1}, we obtain the expected results of Lemma \ref{lemmaeigeinvalue}.
	\end{proof}
	
	\subsection{Computation of the stiffness matrix of the discrete single layer operator}\label{Stifnessmatrix1}
	
	From the single layer operator $\boldsymbol{V}$ given in \eqref{Operators1} and the parametrization \eqref{parametrization} for all $x\in\Gamma_{m}$ and $y\in\Gamma_{\ell}$, we observe that the stiffness matrix $\bold{V}_h$ 
	of the Galerkin linear system \eqref{algebraic} is a $4\mathcal{N}\times4\mathcal{N}$ square matrix with the block structure
	\begin{equation}\label{discretesinglelayer1}
	\bold{V}_h=\begin{pmatrix}
	\bold{V}^h_{\Gamma_{0}\Gamma_{0}}& & \bold{V}^h_{\Gamma_{1}\Gamma_{0}} \\ 
	\bold{V}^h_{\Gamma_{0}\Gamma_{1}} & & \bold{V}^h_{\Gamma_{1}\Gamma_{1}}
	\end{pmatrix},
	\end{equation} 
	where the blocks matrices $\bold{V}^h_{\Gamma_{\ell}\Gamma_{m}}$ for $\ell,m=0,1$ are also the square matrices of size $2\mathcal{N}\times2\mathcal{N}$ which need to be computed efficiently and accurately. In addition, from the single layer operator $V_{\Gamma_{\ell}\Gamma_{m}}$ given in \eqref{operatorV1}, we observe that each matrix $\bold{V}^h_{\Gamma_{\ell}\Gamma_{m}}$ of the discrete single layer operator also have a block structure where the entries are defined by following lemma.
	\begin{lemma}\label{lemmamatrice} 
		The matrices $\bold{V}^h_{\Gamma_{\ell}\Gamma_{m}}$ of the discrete single layer operators of $V_{\Gamma_{\ell}\Gamma_{m}}$ for $\ell,m=0,1$ given in \eqref{operatorV1} have the following block structure 
		\begin{equation}\label{singlelayermatrixblock}
		\bold{V}^h_{\Gamma_{\ell}\Gamma_{m}}=\begin{pmatrix}
		\mathcal{A}^0_{\Gamma_{\ell}\Gamma_{m}} + \mathcal{A}^c_{\Gamma_{\ell}\Gamma_{m}}& & \mathcal{A}^s_{\Gamma_{\ell}\Gamma_{m}} \\ 
		\mathcal{A}^s_{\Gamma_{\ell}\Gamma_{m}} & & \mathcal{A}^0_{\Gamma_{\ell}\Gamma_{m}}-\mathcal{A}^c_{\Gamma_{\ell}\Gamma_{m}}
		\end{pmatrix}, 
		\end{equation}   
		where for $\ell\neq m$ and $p,j=1,\cdots,\mathcal{N}$ we have
		\begin{align*}
		\mathcal{A}^0_{\Gamma_{\ell}\Gamma_{\ell}}[p,j]&=4\pi^2 R_\ell^2 h^2\big(\alpha \ln(R_\ell) + \dfrac{\beta}{2}\big)-4\pi^2 R_\ell^2\alpha\sum_{k>0}\dfrac{\big(c_1^{(0)}(k)\big)^2}{k}\cos\big(2\pi kh(p-j)\big),\\
		\mathcal{A}^c_{\Gamma_{\ell}\Gamma_{\ell}}[p,j]&=-2  R_\ell^2 \beta\sin^2(\pi h)\cos\big(2\pi h(p+j-1)\big),\\
		\mathcal{A}^s_{\Gamma_{\ell}\Gamma_{\ell}}[p,j]&=-2  R_\ell^2 \beta\sin^2(\pi h)\sin\big(2\pi h(p+j-1)\big),\\
		\mathcal{A}^0_{\Gamma_{\ell}\Gamma_{m}}[p,j]&=4\pi^2 R_\ell R_m h^2\big(\alpha \ln(R_0) + \dfrac{\beta}{2}\big)-4\pi^2 R_\ell R_m\alpha\sum_{k>0}\bigg(\dfrac{R_1}{R_0}\bigg)^{|k|}\dfrac{\big(c_1^{(0)}(k)\big)^2}{k}\cos\big(2\pi kh(p-j)\big),\\
		\mathcal{A}^c_{\Gamma_{\ell}\Gamma_{m}}[p,j] &= 2\pi^2 R_\ell R_m \beta h^2 \bigg(\int_0^1\int_0^1 \dfrac{R_\ell^2 \cos 4\pi h(\eta+j-1) +R_m^2\cos 4\pi h(\xi+p-1)}{R_\ell^2+R_m^2-2R_\ell R_m\cos 2\pi h(\xi-\eta+p-j)} \ d\eta \  d\xi  \notag\\
		& \quad -  \int_0^1\int_0^1 \dfrac{2R_\ell R_m \cos 2\pi h(\xi+\eta+p+j-2)}{R_\ell^2+R_m^2-2R_\ell R_m\cos 2\pi h(\xi-\eta + p-j)} \ d\eta \ d\xi \bigg), \notag\\
		\mathcal{A}^s_{\Gamma_{\ell}\Gamma_{m}}[p,j] &= 2\pi^2 R_\ell R_m\beta h^2 \bigg( \int_0^1\int_0^1 \dfrac{R_\ell^2 \sin 4\pi h(\eta + j-1) + R_m^2\sin 4\pi h(\xi+p-1)}{R_\ell^2+R_m^2-2R_\ell R_m\cos 2\pi h(\xi-\eta+p-j)} \, d\eta \ d\xi \notag\\
		& \quad - \int_0^1\int_0^1 \dfrac{2R_\ell R_m \sin 2\pi h(\xi+\eta+p+j-2)}{R_\ell^2+R_m^2-2R_\ell R_m\cos 2\pi h(\xi-\eta+p-j)} \, d\eta \ d\xi\bigg).\notag
		\end{align*}
	\end{lemma}
	\begin{proof}
		By using the Fourier coefficients \eqref{CoefC} we have the following results
		\begin{align}
		\mathcal{A}^0_{\Gamma_\ell\Gamma_m} [p,j]&=\langle A^0_{\Gamma_\ell\Gamma_m} \psi_j^{(0)}, \psi_p^{(0)} \rangle_{\Gamma_m} \qquad \text{for }p,j=1,\cdots,\mathcal{N} \notag \\
		&=2\pi R_m \big\langle \sum_{k \in \mathbb{Z}} c_j^{(0)}(k)A^0_{\Gamma_\ell\Gamma_m} \text{v}_k(\xi)\ , \ \sum_{k \in \mathbb{Z}} c_p^{(0)}(k)\text{v}_k(\xi) \big\rangle \notag\\
		&=\hspace{-.075cm}2\pi R_m c_j^{(0)}\hspace{-.05cm}(0) c_p^{(0)}\hspace{-.05cm}(0) \lambda_{A^0_{\Gamma_\ell\Gamma_m}}^0 \hspace{-.2cm}+ \hspace{-.05cm}2\pi R_\ell\sum_{k=1}^{\infty}\hspace{-.05cm}\lambda_{A^0_{\Gamma_\ell\Gamma_m}}^k\hspace{-.05cm}\big[c_j^{(0)}\hspace{-.02cm}(k)c_p^{(0)}\hspace{-.02cm}(-k) + c_j^{(0)}\hspace{-.02cm}(-k)c_p^{(0)}\hspace{-.02cm}(k)\big] \notag\\
		&=2\pi R_m \big(c_1^{(0)}(0)\big)^2 \lambda_{A^0_{\Gamma_\ell\Gamma_m}}^0 + 2\pi R_m\sum_{k=1}^{\infty}\lambda_{A^0_{\Gamma_\ell\Gamma_m}}^k\big(c_1^{(0)}(k)\big)^2\big[e^{i2\pi kh(p-j)}+e^{-i2\pi kh(p-j)}\big] \notag\\
		&=2\pi R_m h^2 \lambda_{A^0_{\Gamma_\ell\Gamma_m}}^0 + 4\pi R_m\sum_{k=1}^{\infty}\lambda_{A^0_{\Gamma_\ell\Gamma_m}}^k\big(c_1^{(0)}(k)\big)^2\cos \big[2\pi kh(p-j)\big]. \label{A.1}\notag
		\end{align}
		By using the eigenvalues defined in Lemma \ref{lemmaeigeinvalue}, we derive the expected results of the matrices $\mathcal{A}^0_{\Gamma_\ell\Gamma_\ell}$ and $\mathcal{A}^0_{\Gamma_\ell\Gamma_m}$ for $\ell,m=0,1$ and $\ell\neq m$.
		
		Next, for the computation of the matrices $\mathcal{A}^c_{\Gamma_\ell\Gamma_m}$ for $\ell,m=0,1$, we use boundary integral operators $A^c_{\Gamma_\ell\Gamma_m}$ given in \eqref{simplifieroperators1}-\eqref{simplifieroperators2} and we obtain 
		\begin{align}
		\mathcal{A}^c_{\Gamma_\ell\Gamma_m} [p,j]&=\langle A^c_{\Gamma_\ell\Gamma_m} \psi_j^{(0)}, \psi_p^{(0)} \rangle_{\Gamma_m} \notag \\
		&= \hspace{-0.1cm}2\pi^2R_m R_\ell \beta \hspace{-0.1cm} \int_0^1\hspace{-0.2cm} \psi_p^{(0)}(\xi) \bigg(\hspace{-0.1cm} \int_0^1 \hspace{-0.1cm} \dfrac{R_\ell^2 \cos 4\pi \eta \hspace{-0.01cm} + \hspace{-0.01cm}R_m^2\cos 4\pi\xi\hspace{-0.01cm}-\hspace{-0.01cm}2R_\ell R_m \cos 2\pi(\xi\hspace{-0.1cm}+\hspace{-0.1cm}\eta)}{R_\ell^2+R_m^2-2R_\ell R_m\cos 2\pi(\xi-\eta)} \psi_j^{(0)}(\eta) \, d\eta \bigg)d\xi, \notag\\
		&= 2\pi^2R_m R_\ell \beta  \int_{\xi_p}^{\xi_{p+1}}\bigg( \int_{\eta_j}^{\eta_{j+1}} \dfrac{R_\ell^2 \cos 4\pi \eta + R_m^2\cos 4\pi\xi - 2R_\ell R_m \cos 2\pi(\xi + \eta)}{R_\ell^2+R_m^2-2R_\ell R_m\cos 2\pi(\xi-\eta)}  \, d\eta \bigg)d\xi, \notag\\
		&=2\pi^2 R_\ell R_m \beta h^2 \bigg(\int_0^1\int_0^1 \dfrac{R_\ell^2 \cos 4\pi h(\eta+j-1) +R_m^2\cos 4\pi h(\xi+p-1)}{R_\ell^2+R_m^2-2R_\ell R_m\cos 2\pi h(\xi-\eta+p-j)} \ d\eta \  d\xi  \notag\\
		& \quad -  \int_0^1\int_0^1 \dfrac{2R_\ell R_m \cos 2\pi h(\xi+\eta+p+j-2)}{R_\ell^2+R_m^2-2R_\ell R_m\cos 2\pi h(\xi-\eta+p-j)} \ d\eta \ d\xi \bigg). \notag
		\end{align}
		In particular, for $\ell=m$, we obtain
		\begin{align}
		\mathcal{A}^c_{\Gamma_\ell\Gamma_\ell} [p,j]&=-2\pi^2 R_\ell^2 \beta h^2 \int_0^1\int_0^1 \cos 2\pi h(\xi+\eta+p+j-2) \ d\eta \ d\xi  \notag\\
		&=-2\pi R_\ell^2 \beta h \sin(\pi h) \int_0^1 \cos \pi h\big(2\xi+2p+2j-3\big) \  d\xi  \notag\\
		&=-2 R_\ell^2 \beta \sin^2(\pi h) \cos 2\pi h(p+j-1).  \notag
		\end{align}
		Similarly, by using the same above approach with the boundary integral operators $A^s_{\Gamma_\ell\Gamma_m}$, $\ell,m=0,1$ given in \eqref{simplifieroperators1}-\eqref{simplifieroperators2}, we easily obtain the matrices entries $\mathcal{A}^s_{\Gamma_\ell\Gamma_\ell}$ and $\mathcal{A}^s_{\Gamma_\ell\Gamma_m}$ as expected in Lemma \ref{lemmamatrice}.
	\end{proof}
	
	\begin{remark}\label{matricetranspose}
		From Lemma \ref{lemmamatrice}, it is follows that $\mathcal{A}^c_{\Gamma_0\Gamma_1}=\big(\mathcal{A}^c_{\Gamma_1\Gamma_0}\big)^\top$, $\mathcal{A}^s_{\Gamma_0\Gamma_1}=\big(\mathcal{A}^s_{\Gamma_1\Gamma_0}\big)^\top$ and $\mathcal{A}^0_{\Gamma_0\Gamma_1}=\mathcal{A}^0_{\Gamma_1\Gamma_0}$. The matrices $\mathcal{A}^0_{\Gamma_{\ell}\Gamma_{m}}$, $\mathcal{A}^c_{\Gamma_{\ell}\Gamma_{\ell}}$ and $\mathcal{A}^s_{\Gamma_{\ell}\Gamma_{\ell}}$ for $\ell,m=0,1$ are symmetric, in addition $\mathcal{A}^0_{\Gamma_{\ell}\Gamma_{m}}$ for $\ell,m=0,1$ are circulant and will be positive definite if $R_0 < \exp\big(\dfrac{\lambda+\mu}{2(\lambda+3\mu)}\big)$, see, e.g., \cite{Ndjansi,Rjasanow:1995}. From these results, it is easy to observe that the matrices $\bold{V}^h_{\Gamma_{\ell}\Gamma_{\ell}}$ for $\ell=0,1$ are circulant and symmetric while the matrices $\bold{V}^h_{\Gamma_{0}\Gamma_{1}}$ and $\bold{V}^h_{\Gamma_{1}\Gamma_0}$ satisfy $\big(\bold{V}^h_{\Gamma_0\Gamma_1}\big)^\top = \bold{V}^h_{\Gamma_1\Gamma_0}$.
	\end{remark}
	Next, the proof of the following lemma can be constructed similarly as in \cite[Lemma 4, p 4]{TchoualagL:2025}.
	\begin{lemma}\label{eigeinvalues}
		The eigenvalues of the matrices $\mathcal{A}^0_{\Gamma_{\ell}\Gamma_{\ell}}$ and $\mathcal{A}^0_{\Gamma_1\Gamma_0}$ for $\ell=0,1$ are defined by
		\begin{eqnarray*}
			\lambda^j_{\mathcal{A}^0_{\Gamma_{\ell}\Gamma_{\ell}}} 	&=&	
			\left\{
			\begin{array}{lllll}
				4\pi^2  R_\ell^2 h \big(\alpha \ln(R_\ell)+\dfrac{1}{2}\beta\big) &  \text{for}\hspace{.2cm} j=1,\\
				-2\pi^2 R_\ell^2 \alpha h^2 	\left( \frac{ \sin (\pi \xi_j)}{\pi}\right)^{2}	 \displaystyle 	\sum_{k=0}^{\infty}  \left[\frac{1}{(k + \xi_j)^3} 	+  \frac{1}{(k + 1-\xi_j)^3} \right]   &  
				\text{for} \hspace{.2cm} j \geq 2,
			\end{array}\right.
		\end{eqnarray*}
		\begin{eqnarray*}
			\lambda^j_{\mathcal{A}^0_{\Gamma_1\Gamma_0}} 	&=&	
			\left\{
			\begin{array}{lllll}
				4\pi^2  R_0 R_1 h \big(\alpha \ln(R_0)+\dfrac{1}{2}\beta\big) &  \text{for}\hspace{.2cm} j=1,\\
				-2\pi^2 R_0 R_1 \alpha h^2 	\left( \frac{ \sin (\pi \xi_j)}{\pi}\right)^{2}	 \displaystyle 	\sum_{k=0}^{\infty} \bigg(\dfrac{R_1}{R_0} \bigg)^{\mathcal{N}k} \left[\frac{\big(\frac{R_1}{R_0}\big)^{j-1}}{(k + \xi_j)^3} 	+  \frac{\big(\frac{R_1}{R_0}\big)^{\mathcal{N}-j+1}}{(k + 1-\xi_j)^3} \right]   &  
				\text{for} \hspace{.2cm} j \geq 2,
			\end{array}\right.
		\end{eqnarray*}
		with  $\xi_j=(j-1)/\mathcal{N}$ and  $h=1/\mathcal{N}$.
	\end{lemma}
	\begin{definition}\label{Fouriermatrixdefinition}
		The discrete Fourier matrices $F$ and $Q$ are defined by
		$$F[p,j]=\cos[2\pi h(p-1)(j-1)]+i\sin[2\pi h(p-1)(j-1)],$$
		\begin{equation}\label{fouriermatrix}
		Q[p,j]=\cos[2\pi h(p-1)(j-1)]+\sin[2\pi h(p-1)(j-1)] \quad \text{for } p,j=1,\cdots,\mathcal{N},
		\end{equation}
		with $Q\cdot Q=\mathcal{N}\cdot I_{\mathcal{N}}$, where $I_{\mathcal{N}}$ is $\mathcal{N}\times\mathcal{N}-$identity matrix. 
	\end{definition}
	Using Definition \ref{Fouriermatrixdefinition}, it can be shown that the matrices $\mathcal{A}^0_{\Gamma_{\ell}\Gamma_{\ell}}$ and $\mathcal{A}^0_{\Gamma_1\Gamma_0}$ for $\ell=0,1$,  are diagonalizable and admit the following representations (see, e.g., \cite{Ndjansi,TchoualagL:2025})
	\begin{equation}\label{A0matrices}
	\mathcal{A}^0_{\Gamma_{\ell}\Gamma_{\ell}}=\dfrac{1}{\mathcal{N}}Q\mathcal{D}_{\Gamma_{\ell}\Gamma_{\ell}}^0 Q \quad \text{and}\quad \mathcal{A}^0_{\Gamma_1\Gamma_0}=\dfrac{1}{\mathcal{N}}Q\mathcal{D}_{\Gamma_1\Gamma_0}^0 Q,
	\end{equation}
	where $\mathcal{D}_{\Gamma_{\ell}\Gamma_{\ell}}^0=\text{diag}\big(\lambda^1_{\mathcal{A}^0_{\Gamma_{\ell}\Gamma_{\ell}}},\cdots,\lambda_{\mathcal{A}^0_{\Gamma_{\ell}\Gamma_{\ell}}}^\mathcal{N} \big)$ and $\mathcal{D}_{\Gamma_1\Gamma_0}^0=\text{diag}\big(\lambda^1_{\mathcal{A}^0_{\Gamma_1\Gamma_0}},\cdots,\lambda_{\mathcal{A}^0_{\Gamma_1\Gamma_0}}^\mathcal{N} \big)$, with $\lambda^j_{\mathcal{A}^0_{\Gamma_{\ell}\Gamma_{\ell}}}$ and $\lambda^j_{\mathcal{A}^0_{\Gamma_1\Gamma_0}}$ for $j=1,\cdots,\mathcal{N}$, given in Lemma \ref{eigeinvalues}.
	In addition, these eigenvalues $\lambda^j_{\mathcal{A}^0_{\Gamma_{\ell}\Gamma_{\ell}}}$ and $\lambda^j_{\mathcal{A}^0_{\Gamma_1\Gamma_0}}$, satisfy the relations:
	\begin{equation*} 
	\lambda_{\mathcal{A}^0_{\Gamma_\ell\Gamma_\ell}}=Q\bold{C}_{\mathcal{A}^0_{\Gamma_\ell\Gamma_\ell}}\quad \text{and} \quad \lambda_{\mathcal{A}^0_{\Gamma_1\Gamma_0}}=Q\bold{C}_{\mathcal{A}^0_{\Gamma_1\Gamma_0}} \quad\text{for } \ell=0,1,
	\end{equation*}
	where $\bold{C}_{\mathcal{A}^0_{\Gamma_\ell\Gamma_\ell}}$ and $\bold{C}_{\mathcal{A}^0_{\Gamma_1\Gamma_0}}$ are the first columns of the matrices $\mathcal{A}^0_{\Gamma_\ell\Gamma_\ell}$ and $\mathcal{A}^0_{\Gamma_1\Gamma_0}$ respectively. 
	
	Similarly, the symmetric matrices $\mathcal{A}^c_{\Gamma_{\ell}\Gamma_{\ell}}$ and $\mathcal{A}^s_{\Gamma_{\ell}\Gamma_{\ell}}$ for $\ell=0,1$, can also be written as follows
	\begin{equation}\label{Acmatrices}
	\mathcal{A}^c_{\Gamma_{\ell}\Gamma_{\ell}}=\dfrac{1}{\mathcal{N}} \mathcal{B}_{\Gamma_{\ell}\Gamma_{\ell}}Q\mathcal{D}^cQ\quad \text{and}\quad
	\mathcal{A}^s_{\Gamma_{\ell}\Gamma_{\ell}}=\dfrac{1}{\mathcal{N}} \mathcal{B}_{\Gamma_{\ell}\Gamma_{\ell}}Q\mathcal{D}^sQ,
	\end{equation} 
	where $\mathcal{B}_{\Gamma_{\ell}\Gamma_{\ell}}=-  \beta \big( \pi R_\ell c_1^{(0)} (1)\big)^2$,
	\begin{equation*}
	\mathcal{D}^c = \begin{pmatrix}
	0 & 0 && 0 && 0&&\cdots&& 0 \\
	0 & -\gamma_\mathcal{N} && 0 && 0&&\cdots&& \zeta_\mathcal{N} \\
	0 & 0 && 0 && 0&&\cdots&& 0 \\
	\vdots & \vdots && \vdots && \ddots&&\cdots&& \vdots \\
	0 & 0 && 0 && 0&&\cdots&& 0 \\
	0 & \zeta_\mathcal{N} && 0 &&0&& \cdots&& \gamma_\mathcal{N} \\
	\end{pmatrix},\quad
	\mathcal{D}^s= \begin{pmatrix}
	0 & 0 && 0 && 0 &&\cdots&& 0 \\
	0 & \zeta_\mathcal{N} && 0 &&0 && \cdots&& \gamma_\mathcal{N} \\
	0 & 0 && 0 && 0 &&\cdots&& 0 \\
	\vdots & \vdots && \vdots && \ddots &&\cdots&& \vdots \\
	0 & 0 && 0 && 0 &&\cdots&& 0 \\
	0 & \gamma_\mathcal{N} && 0 && 0 &&\cdots&& -\zeta_\mathcal{N} \\
	\end{pmatrix}
	\end{equation*}
	with $\zeta_\mathcal{N} =\mathcal{N} \cos \frac{ 2 \pi}{\mathcal{N}}$ and $\gamma_\mathcal{N}= \mathcal{N} \sin \frac{ 2 \pi}{\mathcal{N}}$.
	
	From the above results, the matrices $\bold{V}^h_{\Gamma_{\ell}\Gamma_{\ell}}$ and $\bold{V}^h_{\Gamma_1\Gamma_0}$ for $\ell=0,1$ can be written as follows
	\begin{align}
	\bold{V}^h_{\Gamma_{\ell}\Gamma_{\ell}}&= \dfrac{1}{\mathcal{N}}\begin{pmatrix}
	Q& \mathcal{O} \\ 
	\mathcal{O} & Q
	\end{pmatrix}
	\begin{pmatrix}
	\mathcal{D}^0_{\Gamma_{\ell}\Gamma_{\ell}} + \mathcal{B}_{\Gamma_{\ell}\Gamma_{\ell}}\mathcal{D}^c&  \mathcal{D}^c \\ 
	\mathcal{D}^c  & \mathcal{D}^0_{\Gamma_{\ell}\Gamma_{\ell}} - \mathcal{B}_{\Gamma_{\ell}\Gamma_{\ell}}\mathcal{D}^c 
	\end{pmatrix}
	\begin{pmatrix}
	Q& \mathcal{O} \\ 
	\mathcal{O} & Q
	\end{pmatrix} \label{Decompositionoffdiagonalsinglelayer}\\
	\bold{V}^h_{\Gamma_{1}\Gamma_0}&= \begin{pmatrix}
	\dfrac{1}{\mathcal{N}} Q\mathcal{D}^0_{\Gamma_{1}\Gamma_{0}}Q + \mathcal{A}^c_{\Gamma_{1}\Gamma_{0}}&  \mathcal{A}^s_{\Gamma_{1}\Gamma_{0}} \\ 
	\mathcal{A}^s_{\Gamma_{1}\Gamma_{0}}  & \dfrac{1}{\mathcal{N}} Q\mathcal{D}^0_{\Gamma_{1}\Gamma_{0}}Q - \mathcal{A}^c_{\Gamma_{1}\Gamma_{0}} 
	\end{pmatrix}\label{Decompositionoffdiagonalsinglelayer1}
	\end{align}
	with $\mathcal{O}$ being the $\mathcal{N}\times \mathcal{N}$ zero matrix.
	\section{Computation of the matrix $\bold{K}_h$ }\label{Evaluationoftheright}
	In this section, we compute efficiently and accurately the matrix $\bold{K}_h$ of the discrete double layer operator in order to fast evaluate the right-hand side of Eq. \eqref{algebraic}. To this end, the double layer operators given in \eqref{operatorK} and \eqref{Operators1} must be regularized, because in their original form they are not suitable for direct treatment due to the strong singularity of the kernel. This regularization reduces the singularity to at least a weak one, enabling a stable numerical evaluation.
	\subsection{Regularization and efficient computation of the double layer operator $\bold{K}$ given in \eqref{Operators1}}\label{regularization}
	In this section, Günter derivative and integration by part are used for the regularization of the double layer operator. Similar results can be found in \cite{Nedelec:1982} for the Laplace equation and Helmholtz problem, and in \cite{Ndjansi,Ndjansi:2025} for the linear elasticity problems on a disk domain. 
	\begin{definition}
		Let the parametrization of the boundary $\Gamma_{\ell}$ for $\ell=0,1$ given as in \eqref{parametrization}. The Günter derivative along the boundary  $\Gamma_{\ell}$, with respect to $y\in\Gamma_{\ell}$, is defined by
		\begin{align}
		\mathcal{M}_y (.) = \frac{\partial (.) }{\partial \bold{n}} - \bold{n}(y)\hspace{.1cm} \text{div }(.) + \bold{n}(y)\times\hspace{.1cm} \text{curl }(.):=
		\begin{pmatrix}
		0 &&  n_2 \frac{\partial}{\partial y_1} - n_1 \frac{\partial}{\partial y_2}\\
		n_1 \frac{\partial}{\partial y_2} - n_2 \frac{\partial}{\partial y_1} && 0
		\end{pmatrix}.\label{Gunterderivative}
		\end{align}
	\end{definition}
	For any vector $\bold{{w}}$, by using the boundary stress $\gamma_{1,y}^{int}\bold{{w}}$ defined in \eqref{boundarystress} into the Günter derivative \eqref{Gunterderivative}, we can rewrite the boundary stress $\gamma_{1,y}^{int}\bold{{w}}$ as follows:
	\begin{equation}
	(\gamma_{1,y}^{int}\hspace{.1cm} \bold{{w}})^\top = 2 \mu \hspace{.1cm} \mathcal{M}_y \bold{{w}} + (\lambda + 2 \mu) \hspace{.1cm}\text{div} \hspace{.1cm}\bold{{w}} \hspace{.1cm} \bold{n}(y) - \mu \hspace{.1cm} \bold{n}(y)\times\hspace{.1cm} \text{curl} \hspace{.1cm}\bold{{w}}.
	\label{3.14}
	\end{equation}
	Furthermore, by using the fundamental solution $G^{*}$ given by Eq. \eqref{fondamentalsolu} or \eqref{fondamentalsolutiondecomposition} we have
	\begin{equation}
	(\gamma_{1,y}^{int} G^{*})^\top = 2 \mu (\mathcal{M}_y G^{*} )^\top +  \mathcal{M}_y(\Delta_y \widetilde{G}^* ) + \frac{\partial}{\partial \bold{n}(y)} \Delta \widetilde{G}^* \  \textbf{I}_2
	\label{3.15}
	\end{equation}
	with $ \textbf{I}_2$ the $2 \times 2$-identity matrix and
	\begin{equation*}
	\widetilde{G}^{*}(z) = -\frac{1}{8 \pi} z^2 \ln(z) \quad \text{with} \hspace{.15cm} z=\vert y-x\vert,
	\end{equation*}
	the solution of the equation
	\begin{equation*}
	\Delta_y \widetilde{G}^*(z) = -\frac{1}{2 \pi} \ln ( z) := G^{*}_\Delta (z),
	\end{equation*}
	where $G^{*}_\Delta (z) $ is the fundamental solution for the Laplace operator, see \cite[p. 2]{TchoualagL:2025}. By using the parametrization \eqref{parametrization} with the variables $x$ and $y$ as given in \eqref{parametrization2}, 
	we obtain from \eqref{3.15}
	\begin{equation}
	(\gamma_{1,y}^{int} G^{*}_{|\Gamma_{\ell}})^\top = \frac{(-1)^\ell\mu}{\pi R_\ell} \frac{d}{ d \eta}
	\begin{pmatrix}
	- G^{*}_{12} &&  G^{*}_{11} \\
	-G^{*}_{22} &&   G^{*}_{12} \\
	\end{pmatrix}
	+ \frac{(-1)^\ell}{2 \pi R_\ell} \frac{d}{ d \eta}
	\begin{pmatrix}
	0 &&  - G^{*}_\Delta \\
	G^{*}_\Delta &&  0\\
	\end{pmatrix}
	+
	\begin{pmatrix}
	\frac{\partial G^{*}_\Delta}{\partial \bold{n} (y)} &&   0\\
	0 &&  \frac{\partial G^{*}_\Delta }{\partial \bold{n} (y)} \\
	\end{pmatrix}.
	\label{3.16}
	\end{equation}
	By applying integration by parts, the double-layer integral operator given in \eqref{operatorK} can be expressed as
	\begin{align}
	( K_{\Gamma_\ell\Gamma_m} \bold{u}) \big(x(\xi)\big) &= \int_{\Gamma_\ell} \big[\gamma_{1,y}^{int} G^{*}\big(x(\xi), y(\eta)\big)\big]^\top  \hspace{.1cm} \bold{u}\big(y(\eta)\big) ds_{y}\notag\\
	&= (-1)^\ell 2 \mu \int_{0}^1 \begin{pmatrix}
	G^{*}_{12} &  -G^{*}_{11} \\
	G^{*}_{22} &   -G^{*}_{12} \\
	\end{pmatrix}
	\frac{d \bold{u}}{ d \eta} d\eta
	+ (-1)^\ell
	\int_{0}^1
	\begin{pmatrix}
	0 &    G^{*}_\Delta \\
	-  G^{*}_\Delta &  0\\
	\end{pmatrix}
	\frac{d \bold{u}}{ d \eta} d\eta  \label{3.17}\\
	& \quad +
	2 \pi R_\ell
	\int_{0}^1
	\begin{pmatrix}
	\frac{\partial  G^{*}_\Delta }{\partial \bold{n}_y} &&   0\\
	0 &&  \frac{\partial  G^{*}_\Delta }{\partial \bold{n}_y} \\
	\end{pmatrix}
	\bold{u}(\eta) d\eta\quad \text{for }\ell,m=0,1.\notag
	\end{align}
	Furthermore, as found in \cite[p. 3]{TchoualagL:2025}, the double layer for the Laplace equation is given by
	\begin{equation}\label{doublelayerlaplace}
	( K_{\Gamma_\ell\Gamma_m}^\Delta u) \big(x(\xi)\big)=\int_{\Gamma_{\ell}}
	\frac{\partial }{\partial n_y}G^{*}_\Delta \big(x(\xi), y(\eta)\big)u\big(y(\eta)\big) ds_y \quad \text{for }\ell,m=0,1.
	\end{equation}
	By using \eqref{doublelayerlaplace} into \eqref{3.17}, we deduce that 
	\begin{align}
	( K_{\Gamma_\ell\Gamma_m} \bold{u}) \big(x(\xi)\big) &= (-1)^\ell 2 \mu \int_{0}^1 \begin{pmatrix}
	G^{*}_{12} &  -G^{*}_{11} \\
	G^{*}_{22} &   -G^{*}_{12} \\
	\end{pmatrix}
	\frac{d \bold{u}}{ d \eta} d\eta
	+ (-1)^\ell
	\int_{0}^1
	\begin{pmatrix}
	0 &    G^{*}_\Delta \\
	-  G^{*}_\Delta &  0\\
	\end{pmatrix}
	\frac{d \bold{u}}{ d \eta} d\eta  \label{doublelayer}\\
	& \quad +
	\begin{pmatrix}
	K_{\Gamma_\ell\Gamma_m}^\Delta &&   0\\
	0 &&  K_{\Gamma_\ell\Gamma_m}^\Delta \\
	\end{pmatrix}
	\bold{u}(\xi) \quad \text{for }\ell,m=0,1 \notag
	\end{align}
	and therefore setting $\widetilde{K}_{\Gamma_\ell\Gamma_\ell}=\dfrac{1}{2}I+ K_{\Gamma_\ell\Gamma_\ell}$ for $\ell=0,1,$ we have
	\begin{align}
	\big(\widetilde{K}_{\Gamma_\ell\Gamma_\ell} \bold{u}\big) \big(x(\xi)\big)&= (-1)^\ell 2 \mu \int_{0}^1 \begin{pmatrix}
	G^{*}_{12} &  -G^{*}_{11} \\
	G^{*}_{22} &   -G^{*}_{12} \\
	\end{pmatrix}
	\frac{d \bold{u}}{ d \eta} d\eta + (-1)^\ell
	\int_{0}^1
	\begin{pmatrix}
	0 &    G^{*}_\Delta \\
	-  G^{*}_\Delta &  0\\
	\end{pmatrix}
	\frac{d \bold{u}}{ d \eta} d\eta  \notag\\
	& \quad +
	\begin{pmatrix}
	\dfrac{1}{2}+K_{\Gamma_\ell\Gamma_\ell}^\Delta &   0\\
	0 &  \dfrac{1}{2}+K_{\Gamma_\ell\Gamma_\ell}^\Delta \\
	\end{pmatrix}
	\bold{u}(\xi).\label{doublelayer_ell}
	\end{align}
	In the next section, the discrete double layer matrix is efficiently computed by using the single layer matrix given in \eqref{discretesinglelayer1}, the single layer and double layer matrices for the   Laplace equation in a ring domain given in \cite{TchoualagL:2025}. Indeed, from the results \eqref{doublelayer} and \eqref{doublelayer_ell}, we remark that the  first integral terms will be identifies with the single layer matrices $\bold{V}^h_{\Gamma_{\ell}\Gamma_{m}}$ given by \eqref{singlelayermatrixblock} while the second and third terms integral will be identify with the matrices  $\bold{V}^\Delta_{\Gamma_{\ell}\Gamma_{m}}$ and $\bold{K}^\Delta_{\Gamma_{\ell}\Gamma_{m}}$  of the discrete single layer and double layer operators  for the Laplace equation in a ring domain, respectively, see \cite[p. 4, Eqs. (26) and (30)]{TchoualagL:2025}. 
	\subsection{Matrix $\bold{K}_h$ of the discrete double layer operator} \label{discretedoubellayer}
	Based on the Galerkin discretization given in section \ref{GalerkinBEM} and the efficient evaluation of the boundary double layer operators in section \ref{regularization}, the discrete double layer matrix  $\bold{K}_h$ of the right-hand side of Eq. \eqref{algebraic} is a $4\mathcal{N}\times 4\mathcal{N}$ square matrix with the following block structure
	\begin{eqnarray} \label{DiscreteDoublelayer}
	\bold{K}_h=\begin{pmatrix}
	\bold{\widetilde{K}}_{\Gamma_0\Gamma_0}^h&&\bold{K}_{\Gamma_1\Gamma_0}^h \\ 
	\bold{K}_{\Gamma_0\Gamma_1}^h& & \bold{\widetilde{K}}_{\Gamma_1\Gamma_1}^h
	\end{pmatrix},
	\end{eqnarray} 
	where 
	$$\bold{\widetilde{K}}^h_{\Gamma_\ell\Gamma_\ell} [p,j]=\left\langle \left(\dfrac{1}{2}I+{K}_{\Gamma_\ell\Gamma_\ell}\right) \psi^{(1)}_{j}, \psi^{(0)}_{p}\right\rangle_{\Gamma_\ell} \text{~ and ~} \bold{K}_{\Gamma_\ell\Gamma_m}^h [p,j]=\left\langle K_{\Gamma_\ell\Gamma_m} \psi^{(1)}_{j}, \psi^{(0)}_{p}\right\rangle_{\Gamma_m},$$
	for $p,j=1,\cdots \mathcal{N}$; $\ell,m=0,1$ and $\ell\neq m$. From Eqs. \eqref{doublelayer} and \eqref{doublelayer_ell}, we observe that the matrices
	$\bold{\widetilde{K}}_{\Gamma_\ell\Gamma_\ell}^h$ and $\bold{{K}}_{\Gamma_\ell\Gamma_m}^h$ are the $2\mathcal{N}\times 2\mathcal{N}$ square matrices with the block structure
	\begin{eqnarray} \label{Discretedoublelayer}
	\bold{\widetilde{K}}_{\Gamma_\ell\Gamma_\ell}^h=\begin{pmatrix}
	\bold{\widetilde{K}}_{\Gamma_\ell\Gamma_\ell}^{11}&&\bold{\widetilde{K}}_{\Gamma_\ell\Gamma_\ell}^{12} \\ 
	\bold{\widetilde{K}}_{\Gamma_\ell\Gamma_\ell}^{21}& & \bold{\widetilde{K}}_{\Gamma_\ell\Gamma_\ell}^{22}
	\end{pmatrix} \quad \text{and}\quad 
	\bold{{K}}_{\Gamma_\ell\Gamma_m}^h=\begin{pmatrix}
	\bold{{K}}_{\Gamma_\ell\Gamma_m}^{11}&&\bold{{K}}_{\Gamma_\ell\Gamma_m}^{12} \\ 
	\bold{{K}}_{\Gamma_\ell\Gamma_m}^{21}& & \bold{{K}}_{\Gamma_\ell\Gamma_m}^{22}
	\end{pmatrix},
	\end{eqnarray}
	where
	\begin{align*}
	\bold{\widetilde{K}}^{11}_{\Gamma_\ell\Gamma_\ell} [p,j]&=(-1)^\ell 4\mu \pi R_\ell\int_{0}^{1}\int_{0}^{1}G^*_{12}\big(x(\xi),y(\eta)\big)\frac{d}{d\eta}\psi_j^{(1)}(\eta)\psi_{p}^{(0)}(\xi)\ d\eta \ d\xi + \bold{\widetilde{K}}^{\Delta}_{\Gamma_\ell\Gamma_\ell}[p,j],\\
	&=(-1)^\ell\dfrac{\mu \mathcal{N}}{\pi R_\ell} \mathcal{A}^s_{\Gamma_\ell\Gamma_\ell}[p,j]+\bold{\widetilde{K}}^{\Delta}_{\Gamma_\ell\Gamma_\ell}[p,j],
	\end{align*}
	\begin{align*}
	\bold{\widetilde{K}}^{22}_{\Gamma_\ell\Gamma_\ell}[p,j]&=-(-1)^\ell 4\mu \pi R_\ell \int_{0}^{1}\int_{0}^{1}G^*_{12}\big(x(\xi),y(\eta)\big)\frac{d}{d\eta}\psi_j^{(1)}(\eta)\psi_{p}^{(0)}(\xi)\ d\eta \ d\xi + \bold{\widetilde{K}}^{\Delta}_{\Gamma_\ell\Gamma_\ell}[p,j], \\
	&=-(-1)^\ell\dfrac{\mu \mathcal{N}}{\pi R_\ell} \mathcal{A}^s_{\Gamma_\ell\Gamma_\ell}[p,j]+\bold{\widetilde{K}}^{\Delta}_{\Gamma_\ell\Gamma_\ell}[p,j],
	\end{align*}
	\begin{align*}
	\bold{\widetilde{K}}^{12}_{\Gamma_\ell\Gamma_\ell}[p,j]&=-(-1)^\ell 4\mu \pi R_\ell \int_{0}^{1}\hspace{-0.1cm}\int_{0}^{1}\hspace{-0.125cm}G^*_{11}\big(x(\xi),y(\eta)\big)\frac{d}{d\eta}\psi_j^{(1)}(\eta)\psi_{p}^{(0)}(\xi) \ d\eta d\xi  \\
	&\qquad+(-1)^\ell 2 \pi R_\ell\int_{0}^{1}\hspace{-0.1cm}\int_{0}^{1}\hspace{-0.125cm}G_{\Delta}^*\big(x(\xi),y(\eta)\big)\frac{d}{d\eta}\psi_j^{(1)}(\eta)\psi_{p}^{(0)}(\xi) \ d\eta \ d\xi,\notag \\
	&=-(-1)^\ell\dfrac{\mu \mathcal{N}}{\pi R_\ell} \big(\mathcal{A}^0_{\Gamma_\ell\Gamma_\ell}[p,j] + \mathcal{A}^c_{\Gamma_\ell\Gamma_\ell}[p,j]\big)+(-1)^\ell\dfrac{\mathcal{N}}{2\pi R_\ell}\bold{V}^{\Delta}_{\Gamma_\ell\Gamma_\ell}[p,j],
	\end{align*}
	\begin{align*}
	\bold{\widetilde{K}}^{21}_{\Gamma_\ell\Gamma_\ell}[p,j]&=(-1)^\ell 4\mu \pi R_\ell \int_{0}^{1}\hspace{-0.1cm}\int_{0}^{1}\hspace{-0.125cm}G^*_{22}\big(x(\xi),y(\eta)\big)\frac{d}{d\eta}\psi_j^{(1)}(\eta)\psi_{p}^{(0)}(\xi) \ d\eta d\xi \notag \\
	&\qquad-(-1)^\ell 2 \pi R_\ell\int_{0}^{1}\hspace{-0.1cm}\int_{0}^{1}\hspace{-0.125cm}G_{\Delta}^*\big(x(\xi),y(\eta)\big)\frac{d}{d\eta}\psi_j^{(1)}(\eta)\psi_{p}^{(0)}(\xi) \ d\eta \ d\xi,  \\
	&=(-1)^\ell\dfrac{\mu \mathcal{N}}{\pi R_\ell} \big(\mathcal{A}^0_{\Gamma_\ell\Gamma_\ell}[p,j] - \mathcal{A}^c_{\Gamma_\ell\Gamma_\ell}[p,j]\big)-(-1)^\ell\dfrac{\mathcal{N}}{2\pi R_\ell}\bold{V}^{\Delta}_{\Gamma_\ell\Gamma_\ell}[p,j],
	\end{align*}
	\begin{align*}
	\bold{K}^{11}_{\Gamma_\ell\Gamma_m} [p,j]&=(-1)^\ell 4\mu \pi R_m\int_{0}^{1}\int_{0}^{1}G^*_{12}\big(x(\xi),y(\eta)\big)\frac{d}{d\eta}\psi_j^{(1)}(\eta)\psi_{p}^{(0)}(\xi)\ d\eta \ d\xi + \bold{K}^{\Delta}_{\Gamma_\ell\Gamma_m}[p,j]  \\
	&=(-1)^\ell\dfrac{\mu \mathcal{N}}{\pi R_\ell} \mathcal{A}^s_{\Gamma_\ell\Gamma_m}[p,j]+\bold{K}^{\Delta}_{\Gamma_\ell\Gamma_m}[p,j],
	\end{align*}
	\begin{align*}
	\bold{K}^{22}_{\Gamma_\ell\Gamma_m}[p,j]&=-(-1)^\ell 4\mu \pi R_m \int_{0}^{1}\int_{0}^{1}G^*_{12}\big(x(\xi),y(\eta)\big)\frac{d}{d\eta}\psi_j^{(1)}(\eta)\psi_{p}^{(0)}(\xi)\ d\eta \ d\xi + \bold{K}^{\Delta}_{\Gamma_\ell\Gamma_m}[p,j], \\
	&=-(-1)^\ell\dfrac{\mu \mathcal{N}}{\pi R_\ell} \mathcal{A}^s_{\Gamma_\ell\Gamma_m}[p,j]+\bold{K}^{\Delta}_{\Gamma_\ell\Gamma_m}[p,j],
	\end{align*}
	\begin{align*}
	\bold{K}^{12}_{\Gamma_\ell\Gamma_m}[p,j]&=-(-1)^\ell 4\mu \pi R_m \int_{0}^{1}\hspace{-0.1cm}\int_{0}^{1}\hspace{-0.125cm}G^*_{11}\big(x(\xi),y(\eta)\big)\frac{d}{d\eta}\psi_j^{(1)}(\eta)\psi_{p}^{(0)}(\xi) \ d\eta d\xi \notag \\
	&\qquad+(-1)^\ell 2 \pi R_m\int_{0}^{1}\hspace{-0.1cm}\int_{0}^{1}\hspace{-0.125cm}G_{\Delta}^*\big(x(\xi),y(\eta)\big)\frac{d}{d\eta}\psi_j^{(1)}(\eta)\psi_{p}^{(0)}(\xi) \ d\eta \ d\xi,\notag \\
	&=-(-1)^\ell\dfrac{\mu \mathcal{N}}{\pi R_\ell} \big(\mathcal{A}^0_{\Gamma_\ell\Gamma_m}[p,j] + \mathcal{A}^c_{\Gamma_\ell\Gamma_m}[p,j]\big)+(-1)^\ell\dfrac{\mathcal{N}}{2\pi R_\ell}\bold{V}^{\Delta}_{\Gamma_\ell\Gamma_m}[p,j],
	\end{align*}
	\begin{align*}
	\bold{K}^{21}_{\Gamma_\ell\Gamma_m}[p,j]&=(-1)^\ell 4\mu \pi R_m \int_{0}^{1}\hspace{-0.1cm}\int_{0}^{1}\hspace{-0.125cm}G^*_{22}\big(x(\xi),y(\eta)\big)\frac{d}{d\eta}\psi_j^{(1)}(\eta)\psi_{p}^{(0)}(\xi) \ d\eta d\xi \notag \\
	&\qquad-(-1)^\ell 2 \pi R_m\int_{0}^{1}\hspace{-0.1cm}\int_{0}^{1}\hspace{-0.125cm}G_{\Delta}^*\big(x(\xi),y(\eta)\big)\frac{d}{d\eta}\psi_j^{(1)}(\eta)\psi_{p}^{(0)}(\xi) \ d\eta \ d\xi, \\
	&=(-1)^\ell\dfrac{\mu \mathcal{N}}{\pi R_\ell} \big(\mathcal{A}^0_{\Gamma_\ell\Gamma_m}[p,j] - \mathcal{A}^c_{\Gamma_\ell\Gamma_m}[p,j]\big)-(-1)^\ell\dfrac{\mathcal{N}}{2\pi R_\ell}\bold{V}^{\Delta}_{\Gamma_\ell\Gamma_m}[p,j].
	\end{align*}
	This means that, in \eqref{Discretedoublelayer} the matrices $\bold{\widetilde{K}}_{\Gamma_\ell\Gamma_\ell}^h$ and $\bold{K}_{\Gamma_\ell\Gamma_m}^h$ for $\ell,m=0,1$ and $\ell\neq m$ are given as follows
	\begin{eqnarray}
	\bold{\widetilde{K}}_{\Gamma_\ell\Gamma_\ell}^h&=(-1)^\ell\dfrac{\mu \mathcal{N}}{\pi R_\ell}\begin{pmatrix}
	\mathcal{A}^s_{\Gamma_\ell\Gamma_\ell}&&-\mathcal{A}^0_{\Gamma_\ell\Gamma_\ell}-\mathcal{A}^c_{\Gamma_\ell\Gamma_\ell} \\ 
	\mathcal{A}^0_{\Gamma_\ell\Gamma_\ell} - \mathcal{A}^c_{\Gamma_\ell\Gamma_\ell}&& -\mathcal{A}^s_{\Gamma_\ell\Gamma_\ell}
	\end{pmatrix} \notag \\ 
	& \qquad+ \begin{pmatrix}
	\bold{\widetilde{K}}^{\Delta}_{\Gamma_\ell\Gamma_\ell}&&(-1)^\ell\dfrac{\mathcal{N}}{2\pi R_\ell}\bold{V}^{\Delta}_{\Gamma_\ell\Gamma_\ell} \\ 
	-(-1)^\ell\dfrac{\mathcal{N}}{2\pi R_\ell}\bold{V}^{\Delta}_{\Gamma_\ell\Gamma_\ell}&& \bold{\widetilde{K}}^{\Delta}_{\Gamma_\ell\Gamma_\ell}
	\end{pmatrix},\label{Discretedoublelayer1}
	\end{eqnarray} 
	\begin{eqnarray}
	\bold{K}_{\Gamma_\ell\Gamma_m}^h&=(-1)^\ell\dfrac{\mu \mathcal{N}}{\pi R_\ell}\begin{pmatrix}
	\mathcal{A}^s_{\Gamma_\ell\Gamma_m}&&-\mathcal{A}^0_{\Gamma_\ell\Gamma_m}-\mathcal{A}^c_{\Gamma_\ell\Gamma_m} \\ 
	\mathcal{A}^0_{\Gamma_\ell\Gamma_m} - \mathcal{A}^c_{\Gamma_\ell\Gamma_m}&& -\mathcal{A}^s_{\Gamma_\ell\Gamma_m}
	\end{pmatrix} \notag\\
	&+ \begin{pmatrix}
	\bold{K}^{\Delta}_{\Gamma_\ell\Gamma_m}&&(-1)^\ell\dfrac{\mathcal{N}}{2\pi R_\ell}\bold{V}^{\Delta}_{\Gamma_\ell\Gamma_m} \\ 
	-(-1)^\ell\dfrac{\mathcal{N}}{2\pi R_\ell}\bold{V}^{\Delta}_{\Gamma_\ell\Gamma_m}& &\bold{K}^{\Delta}_{\Gamma_\ell\Gamma_m}, \label{Discretedoublelayer2}
	\end{pmatrix}
	\end{eqnarray} 
	where the matrices $\mathcal{A}^0_{\Gamma_\ell\Gamma_m}$, $\mathcal{A}^c_{\Gamma_\ell\Gamma_m}$ and $\mathcal{A}^s_{\Gamma_\ell\Gamma_m}$ for $\ell,m=0,1$ are given in section \ref{Stifnessmatrix1} while the matrices $\bold{\widetilde{K}}^{\Delta}_{\Gamma_\ell\Gamma_\ell}$ and $\bold{K}^{\Delta}_{\Gamma_\ell\Gamma_m}$ are given by (see \cite[p. 5]{TchoualagL:2025})   
	\[\bold{\widetilde{K}}^{\Delta}_{\Gamma_\ell\Gamma_\ell} = \frac{1}{\mathcal{N}} F D_{\bold{\widetilde{K}}^{\Delta}_{\Gamma_\ell\Gamma_\ell}} F^{*} \text{ and } \bold{K}_{\Gamma_\ell\Gamma_m}^\Delta = \frac{1}{\mathcal{N}} F D_{\bold{K}^\Delta_{\Gamma_\ell\Gamma_m}} F^*,
	\]
	with $F$ the Fourier matrix given in definition \ref{Fouriermatrixdefinition},  
	$D_{\bold{\widetilde{K}}^{\Delta}_{\Gamma_\ell\Gamma_\ell}}=\text{diag}\big(\lambda^1_{\bold{\widetilde{K}}^{\Delta}_{\Gamma_\ell\Gamma_\ell}},\cdots,\lambda^\mathcal{N}_{\bold{\widetilde{K}}^{\Delta}_{\Gamma_\ell\Gamma_\ell}}\big)$ and $D_{\bold{K}^{\Delta}_{\Gamma_\ell\Gamma_m}}=\text{diag}\big(\lambda^1_{\bold{K}^{\Delta}_{\Gamma_\ell\Gamma_m}},\cdots,\lambda^\mathcal{N}_{\bold{K}^{\Delta}_{\Gamma_\ell\Gamma_m}}\big)$ are diagonal matrices formed by the eigenvalues
	\begin{eqnarray*}
		\lambda^j_{\bold{\widetilde{K}}_{\Gamma_\ell\Gamma_\ell}^\Delta} &=&
		\left\{
		\begin{array}{lllll}
			0 & \quad \text{for}\hspace{.2cm} j=1,\\
			\pi h^2 R_\ell^2 \left( \frac{ \sin (\pi \xi_{j})}{\pi}\right)^{3} \displaystyle{\sum_{k=0}^{\infty} \left[  \frac{(-1)^{k}}{(k + \xi_{j})^{3}} + \frac{(-1)^{k}}{(k + 1-\xi_{j})^{3}}\right]}   & \quad 
			\text{for} \hspace{.2cm} j \geq 2,\\
		\end{array}\right.
	\end{eqnarray*}
	\begin{eqnarray*}
		\lambda^j_{\bold{K}_{\Gamma_0\Gamma_1}^\Delta} 	\hspace{-.4cm}&=&	\hspace{-.3cm}
		\left\{
		\begin{array}{lllll}
			-2\pi  h R_1  &  \text{for}\hspace{.2cm} j=1,\\
			\hspace{-.2cm}	-\pi  h R_1 	\hspace{-.1cm}\left( \frac{ \sin (\pi \xi_{j})}{\pi}\right)^{3}	\hspace{-.1cm} \displaystyle \left[	\sum_{k=0}^{\infty} (-1)^k \bigg(\dfrac{R_1}{R_0}\bigg)^{\mathcal{N}k} 	\hspace{-.1cm} \bigg(\frac{\big(R_1/R_0\big)^{j-1}}{(k + \xi_{j})^{3}} 	\hspace{-.05cm}+	\hspace{-.05cm}  \frac{\big(R_1 / R_0\big)^{\mathcal{N}-j+1}}{(k + 1-\xi_{j})^{3}}\bigg) \right]   &  
			\text{for} \hspace{.2cm} j \geq 2,
		\end{array}\right.
	\end{eqnarray*}
	and
	\begin{eqnarray*}
		\lambda^j_{\bold{K}_{\Gamma_1\Gamma_0}^\Delta} 	\hspace{-.4cm}&=&	\hspace{-.3cm}
		\left\{
		\begin{array}{lllll}
			0 &  \text{for}\hspace{.2cm} j=1,\\
			\hspace{-.2cm}	-\pi h R_0  	\hspace{-.1cm}\left( \frac{ \sin (\pi \xi_{j})}{\pi}\right)^{3}	\hspace{-.1cm} \displaystyle \left[	\sum_{k=0}^{\infty} (-1)^k \bigg(\dfrac{R_1}{R_0}\bigg)^{\mathcal{N}k} 	\hspace{-.1cm} \bigg(\frac{\big(R_1/R_0\big)^{j-1}}{(k + \xi_{j})^{3}} 	\hspace{-.05cm}+	\hspace{-.05cm}  \frac{\big(R_1/R_0\big)^{\mathcal{N}-j+1}}{(k + 1-\xi_{j})^{3}}\bigg) \right]   &  
			\text{for} \hspace{.2cm} j \geq 2,
		\end{array}\right.
	\end{eqnarray*}
	\section{Semi-direct method for solving the linear system \eqref{algebraic}}\label{semi-direct}
	This section presents a semi-direct method for solving the linear system \eqref{algebraic}, i.e., the Dirichlet problem \eqref{Dirichlet}. This method partially employs the CG-method with and without preconditioner for the efficient evaluation of the action of the inverse matrix of $\bold{V}_h$ on a vector. 
	\subsection{Efficient methods for solving the linear system \eqref{algebraic}}\label{action}
	First, note that the $2\mathcal{N}\times 2\mathcal{N}$ square matrix $\bold{V}^h_{\Gamma_{0}\Gamma_{0}}$ given in \eqref{Decompositionoffdiagonalsinglelayer} is invertible with its inverse matrix given by (see, e.g., \cite{Ndjansi:2025,Ndjansi,TchoualagL:2025})
	\begin{equation}\label{inverse1}
	\big(\bold{V}^h_{\Gamma_{0}\Gamma_{0}}\big)^{-1}\hspace{-0.05cm}= \hspace{-0.03cm} \dfrac{1}{\mathcal{N}}\hspace{-0.03cm}\begin{pmatrix}
	Q& \mathcal{O} \\ 
	\mathcal{O} & Q
	\end{pmatrix}
	\hspace{-0.04cm} \begin{pmatrix}
	I_\mathcal{N} & \mathcal{B}_1\\ 
	\mathcal{O} & I_\mathcal{N}
	\end{pmatrix}
	\hspace{-0.04cm}
	\begin{pmatrix}
	\big(\mathcal{D}^0_{\Gamma_0\Gamma_0} + \mathcal{B}_{\Gamma_0\Gamma_0}\mathcal{D}^c\big)^{-1}&  \mathcal{O} \\ 
	\mathcal{O}  & \mathcal{S}^{-1}_\mathcal{N} 
	\end{pmatrix}\hspace{-0.04cm}
	\begin{pmatrix}
	I_\mathcal{N} & \mathcal{O}\\ 
	\mathcal{B}_1^\top & I_\mathcal{N}
	\end{pmatrix}
	\hspace{-0.04cm}
	\begin{pmatrix}
	Q& \mathcal{O} \\ 
	\mathcal{O} & Q
	\end{pmatrix}
	\end{equation} 
	where
	\begin{equation*}
	\mathcal{B}_1= \begin{pmatrix}
	0 & 0 & 0 & 0 &\cdots& 0 \\
	0 & -a_2 & 0 & 0 &\cdots& b_2\\
	0 & 0 & 0 & 0 &\cdots& 0 \\
	\vdots & \vdots & \vdots & \ddots &\cdots&\vdots \\
	0 & 0 & 0 & 0 &\cdots& 0 \\
	0 & - c_2 & 0 &0 & \cdots&   d_3\\
	\end{pmatrix},\hspace{.10cm}
	\mathcal{S}^{-1}_\mathcal{N} =\begin{pmatrix}
	\frac{1}{\lambda^{1}_{\mathcal{A}^0_{\Gamma_0\Gamma_0}}} & 0 & 0 &0& \cdots&0& 0 \\
	0 & b_1 & 0 &0& \cdots&0& c_1 \\
	0 & 0 & \frac{1}{\lambda^{3}_{\mathcal{A}^0_{\Gamma_0\Gamma_0}}} &0& \cdots&0& 0 \\
	\vdots & \vdots & \vdots &\cdots& \ddots&\vdots& \vdots \\
	0 & 0 & 0 &0& \cdots& \frac{1}{\lambda^{\mathcal{N}-1}_{\mathcal{A}^0_{\Gamma_0\Gamma_0}}}& 0 \\
	0 & c_1 & 0 &0& \cdots&0& d_2 \\
	\end{pmatrix},
	\end{equation*}
	\begin{equation*}
	\big(\mathcal{D}^0_{\Gamma_0\Gamma_0} + \mathcal{B}_{\Gamma_0\Gamma_0}\mathcal{D}^c\big)^{-1} =\begin{pmatrix}
	\frac{1}{\lambda^1_{\mathcal{A}^0_{\Gamma_0\Gamma_0}}} & 0 && 0 && 0 && \cdots&0& 0 \\
	0 & b && 0 && 0 &&\cdots&0& c \\
	0 & 0 && \frac{1}{\lambda^3_{\mathcal{A}^0_{\Gamma_0\Gamma_0}}} &&0 && \cdots&0& 0 \\
	\vdots & \vdots && \vdots  &&\vdots &&\ddots&\vdots& \vdots \\
	0 & 0 && 0 && 0 &&  \cdots&\frac{1}{\lambda^{\mathcal{N}-1}_{\mathcal{A}^0_{\Gamma_0\Gamma_0}}}& 0 \\
	0 & c && 0 &&0 && \cdots&0& d_1 \\
	\end{pmatrix},
	\end{equation*}
	and  $\lambda^j_{\mathcal{A}^0_{\Gamma_0\Gamma_0}}$ for $j=1,...,\mathcal{N}$ the eigenvalues of $\mathcal{A}^0_{\Gamma_0\Gamma_0}$ given in Lemma \ref{eigeinvalues},
	\begin{eqnarray*}
		a &=& \frac{\mathcal{B}_{\Gamma_0\Gamma_0}}{2} \zeta_\mathcal{N}, \hspace{.2cm}  B= \frac{\mathcal{B}_{\Gamma_0\Gamma_0}}{2} \gamma_\mathcal{N}, \hspace{.2cm}  l_2 = \lambda^2_{\mathcal{A}^0_{\Gamma_0\Gamma_0}} - B, \hspace{.2cm}  l_\mathcal{N} = B + \lambda^2_{\mathcal{A}^0_{\Gamma_0\Gamma_0}},\hspace{.2cm} b = \frac{l_\mathcal{N}}{l_\mathcal{N}l_2 - a^2},\\c&=&\frac{a}{a^2-l_\mathcal{N} l_2},\hspace{.2cm}
		d_1 =\frac{l_2}{l_\mathcal{N} l_2 - a^2},\hspace{.2cm} L_2 = l_\mathcal{N} - ( b a^2  + 2 a c B + d_1 B^2 ),\\ L_\mathcal{N} &=& 2 a c B  + l_2 - b B^2 - d_1 a^2,\hspace{.2cm}	a_1 = [  (d_1 -b)B -1]a + ( a^2 - B^2)c,\\ b_1 &=& \frac{L_\mathcal{N}}{L_\mathcal{N} L_2 - a_1^2},\hspace{.2cm} c_1=\frac{a_1}{a_1^2 - L_\mathcal{N} L_2}, \hspace{.2cm}	d_2=\frac{L_2}{L_\mathcal{N} L_2 - a_1^2},\hspace{.2cm} a_2 =  c B + a b,\\ b_2 &=& -(B b-a c),\hspace{.2cm} c_2 = d_1+a c \textbf{},\hspace{.2cm} d_3 = d_1 a -  c B.
	\end{eqnarray*}
	Similarly, the inverse of the stiffness matrix $\bold{V}_h$ given in \eqref{discretesinglelayer1} can be computed explicitly and accurately as follows
	\begin{equation}\label{inverse2}
	\bold{V}_h^{-1} \hspace{-0.05cm}= \hspace{-0.05cm} \begin{pmatrix}
	I_{2\mathcal{N}} && -\big(\bold{V}^h_{\Gamma_{0}\Gamma_{0}}\big)^{-1}\bold{V}^h_{\Gamma_{1}\Gamma_{0}}\\ 
	\mathcal{\tilde{O}} && I_{2\mathcal{N}}
	\end{pmatrix}\hspace{-0.15cm}
	\begin{pmatrix}
	\big(\bold{V}^h_{\Gamma_{0}\Gamma_{0}}\big)^{-1}&  \mathcal{\tilde{O}} \\ 
	\mathcal{\tilde{O}}  & \mathcal{S}^{-1}_{2\mathcal{N}} 
	\end{pmatrix}\hspace{-0.15cm}
	\begin{pmatrix}
	I_{2\mathcal{N}} && \mathcal{\tilde{O}}\\ 
	-\big(\bold{V}^h_{\Gamma_{1}\Gamma_{0}}\big)^\top\big(\bold{V}^h_{\Gamma_{0}\Gamma_{0}}\big)^{-1} && I_{2\mathcal{N}}
	\end{pmatrix}\hspace{-0.11cm},
	\end{equation}   
	where $\mathcal{\tilde{O}}$ is the $2\mathcal{N} \times 2\mathcal{N}$ zero matrix and $I_{2\mathcal{N}}$ is the identity matrix. In addition the $2\mathcal{N} \times 2\mathcal{N}$ matrix  $\mathcal{S}^{-1}_{2\mathcal{N}} $ is the inverse of the matrix
	\begin{equation}
	\mathcal{S}_{2\mathcal{N}} =  \bold{V}^h_{\Gamma_{1}\Gamma_{1}} - \big(\bold{V}^h_{\Gamma_{1}\Gamma_{0}}\big)^\top \big(\bold{V}^h_{\Gamma_{0}\Gamma_{0}}\big)^{-1}\bold{V}^h_{\Gamma_{1}\Gamma_{0}}.
	\end{equation}
	The computation of the inverse matrix $\mathcal{S}^{-1}_{2\mathcal{N}}$ in \eqref{inverse2} is not an easy task. To address this challenge,  we employ the CG-method to iteratively evaluate the action of $\mathcal{S}^{-1}_{2\mathcal{N}}$ on vectors in $\mathbb{R}^{2\mathcal{N}}$, thereby enabling the efficient solution of the linear system \eqref{algebraic}.
	
	\subsection{Resolution of the linear system \eqref{algebraic}}\label{semi-directre_solution}
	
	Let $\bold{g}_\text{h}=\big(\bold{g}_\text{h}^0,\bold{g}_\text{h}^1\big)^\top$ denote the piecewise linear interpolation of the Dirichlet data, defined by $\bold{g}_\text{h}(x)=\bold{g}_\text{h}^0(x)$ for $x\in\Gamma_{0}$ and $\bold{g}_\text{h}(x)=\bold{g}_\text{h}^1(x)$ for $x\in\Gamma_{1}$ with $\bold{g}_\text{h}^0(x)=\big(g_{1,\text{h}}^0(x), g_{2,\text{h}}^0(x)\big)^\top$ and $\bold{g}_\text{h}^1(x)=\big(g_{1,\text{h}}^1(x), g_{2,\text{h}}^1(x)\big)^\top$. By using the discrete double layer matrix computed in Section \ref{discretedoubellayer}, the linear system \eqref{algebraic} is explicitly given as follows:
	\begin{equation}\label{equivalentsystem}
	\bold{V}_h\begin{pmatrix}
	\bold{t}_\text{h}^0 \\ 
	\bold{t}_\text{h}^1
	\end{pmatrix} = \begin{pmatrix}
	\bold{\widetilde{K}}_{\Gamma_{0}\Gamma_{0}}&&\bold{K}_{\Gamma_{1}\Gamma_{0}} \\ 
	\bold{K}_{\Gamma_{0}\Gamma_{1}}& & \bold{\widetilde{K}}_{\Gamma_{1}\Gamma_{1}}
	\end{pmatrix} \begin{pmatrix}\bold{g}_\text{h}^0 \\ 
	\bold{g}_\text{h}^1
	\end{pmatrix}= \bold{b},
	\end{equation}
	where
	\begin{equation}\label{rigth_side}
	\bold{b}:=\begin{pmatrix}
	\bold{b}_1 \\ 
	\bold{b}_2
	\end{pmatrix}=\begin{pmatrix}
	\bold{\widetilde{K}}_{\Gamma_{0}\Gamma_{0}} \bold{g}_\text{h}^0+\bold{K}_{\Gamma_{1}\Gamma_{0}}\bold{g}_\text{h}^1 \\ 
	\bold{K}_{\Gamma_{0}\Gamma_{1}} \bold{g}_\text{h}^0 + \bold{\widetilde{K}}_{\Gamma_{1}\Gamma_{1}}\bold{g}_\text{h}^1
	\end{pmatrix} \in\mathbb{R}^{4\mathcal{N}}.
	\end{equation}
	In addition, by using the inverse matrix \eqref{inverse2}, the solution is computed as follows
	\begin{equation}\label{solution}
	\begin{pmatrix}
	\bold{t}_\text{h}^0 \\ 
	\bold{t}_\text{h}^1
	\end{pmatrix} = \bold{V}_h^{-1} \bold{b}
	= \begin{pmatrix}
	\big(\bold{V}^h_{\Gamma_{0}\Gamma_{0}}\big)^{-1}\bold{b}_1 + \big(\bold{V}^h_{\Gamma_{0}\Gamma_{0}}\big)^{-1}\bold{V}^h_{\Gamma_{1}\Gamma_{0}}\mathcal{S}^{-1}_{2\mathcal{N}} \big[ \big(\bold{V}^h_{\Gamma_{1}\Gamma_{0}}\big)^\top\big(\bold{V}^h_{\Gamma_{0}\Gamma_{0}}\big)^{-1}\bold{b}_1 -\bold{b}_2 \big]\\  \\
	- \mathcal{S}^{-1}_{2\mathcal{N}} \big[ \big(\bold{V}^h_{\Gamma_{1}\Gamma_{0}}\big)^\top\big(\bold{V}^h_{\Gamma_{0}\Gamma_{0}}\big)^{-1}\bold{b}_1 -\bold{b}_2 \big]
	\end{pmatrix}.
	\end{equation}
	Furthermore,  since the computation of the matrix $\mathcal{S}^{-1}_{2\mathcal{N}}$ is not an easy task, then we first consider the given vector  $\bold{u}=\big(\bold{V}^h_{\Gamma_{1}\Gamma_{0}}\big)^\top\big(\bold{V}^h_{\Gamma_{0}\Gamma_{0}}\big)^{-1}\bold{b}_1 -\bold{b}_2\in\mathbb{R}^{2\mathcal{N}}$ and we set 
	\begin{equation}\label{CG-S}
	\mathcal{S}_{2\mathcal{N}} \bold{v} =  \bold{u}.
	\end{equation}
	Next, by applying the CG-method with or without preconditioner on Eq. \eqref{CG-S}, the computation of the vector $\bold{v}$ derive, i.e., $\mathcal{S}^{-1}_{2\mathcal{N}}\bold{u}$ is computed. In addition, in Eqs. \eqref{rigth_side} and \eqref{solution}, the discrete fast Fourier transform (FFT) method can be used to speed up the matrix-vector-multiplication, see, e.g.,  \cite{NdjansiT2025,Ndjansi,TchoualagL:2025}.
	
	\begin{remark}
		The linear system \eqref{equivalentsystem} can also be solved by using the iterative CG method. Although this method allows us to obtain the solution of the linear system of equation \eqref{algebraic}, its resolution time will be significant longer compared to the semi-direct method presented.	
	\end{remark}

	\section{Numerical example}\label{Numericalexample}
	For the numerical results, the domains $\Omega_{0}$ and $\Omega_1$ are chosen as disks centered at the origin $O=(0, 0)^T$ with radii $R_0=0.45$ and $R_1=0.15$ respectively. The Dirichlet boundary value problem for linear elasticity equation is given by
	\begin{equation}
	- \mu  \triangle \bold{\Phi} - (\lambda + \mu ) \text{grad} \hspace{.1cm} \text{div}\hspace{.1cm} \bold{\Phi} = 0 \hspace{.1cm} \text{in} \hspace{.1cm} \Omega,\hspace{.5cm} \bold{\Phi}(x) =\bold{g}(x) \hspace{.1cm} \text{for} \hspace{.1cm} x \in \Gamma,
	\label{example}
	\end{equation}
	where $\Omega=(\Omega_0\backslash\Omega_1)$ and \( \bar{\Gamma} = \Gamma_0 \cup \Gamma_1 \). For the material properties, we assume an incompressible material with Young's modulus $E=5000$ and Poisson's ratio $\nu=0.4$, which correspond to the Lam\'e constants 
	$\lambda= \frac{E \nu}{(1 + \nu)(1 - 2 \nu)} = 7142.9$ and $\mu= \frac{E }{2 (1 + \nu)} = 1785.7$. Next, the exact solution is given by
	\begin{eqnarray*}
		\bold{\Phi}(x) & =& \left(\alpha \ln(\vert x-y_{0}\vert) + \beta \frac{( x_1 -1)^2}{ \vert x-y_0\vert^2}~ , ~  \beta \frac{( x_1 -1)( x_2 -1) }{ \vert x-y_0\vert^2} \right)^\top\\
		\text{with} \hspace{.1cm} \alpha &=& -\frac{1}{4 \pi} \frac{1}{\mu} \frac{\lambda +3 \mu}{\lambda + 2 \mu}, ~  \beta  =  -\alpha \frac{\lambda + \mu}{\lambda + 3 \mu},\hspace{.07cm} y_0 = ( 1.0, 1.0)^\top\hspace{.07cm} \text{and} \hspace{.07cm} x=(x_1, x_2)^\top.
	\end{eqnarray*}
	By the Galerkin discretization in the boundary element method, the discrete formulation of the problem \eqref{example} is equivalent to the linear system \eqref{algebraic} or \eqref{equivalentsystem}. Table \ref{tab} presents a comparison of the total CPU time (in seconds) as well as the number of iteration to setups and solve the linear system \eqref{equivalentsystem} by using three methods. The first method is the iterative CG-method (CGM) applied directly on the system \eqref{equivalentsystem}. The second is the semi-direct method presented in Section \ref{semi-directre_solution}, where Eq. \eqref{CG-S} is solved by using CG-method without preconditioner (SDM-CG). The third method is the semi-direct method, where Eq. \eqref{CG-S} is solved by using the CG-method with preconditioner (SDM-CGP). The $L^2$-norm of the error $\bold{t} - \bold{t}_h$ and the estimated order of convergence (eoc) are presented.

	\begin{figure}[h]
		\centering
		\includegraphics[width=0.495\linewidth]{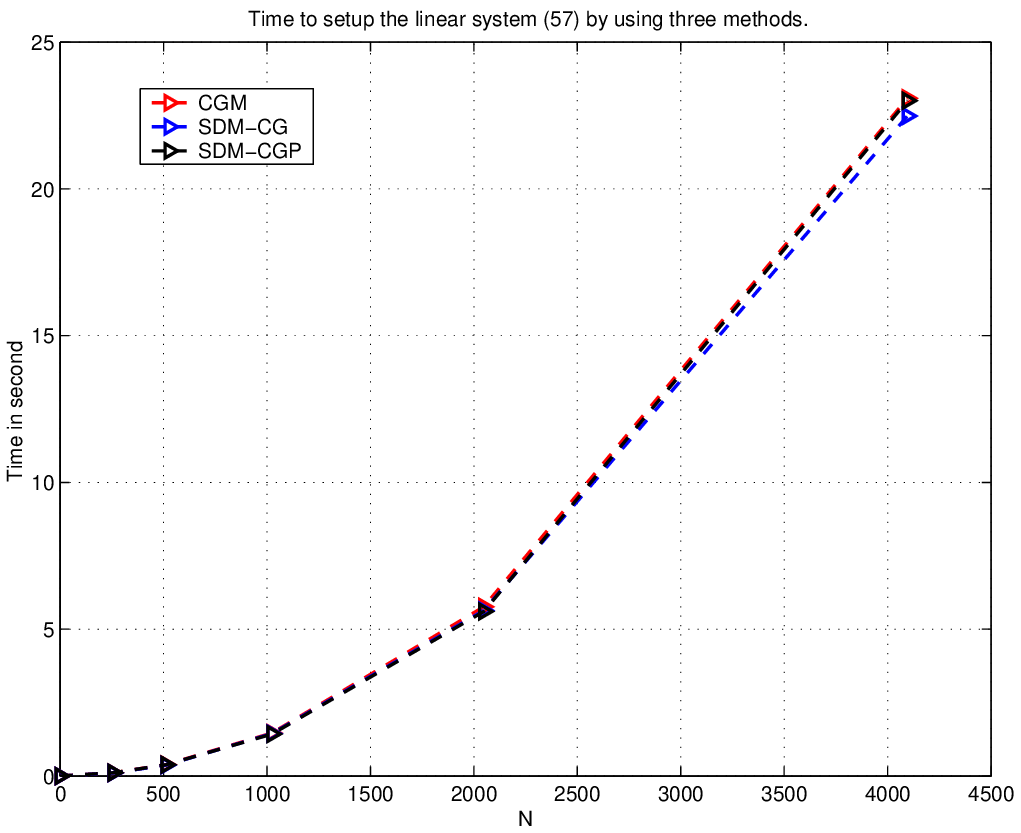}
		\includegraphics[width=0.495\linewidth]{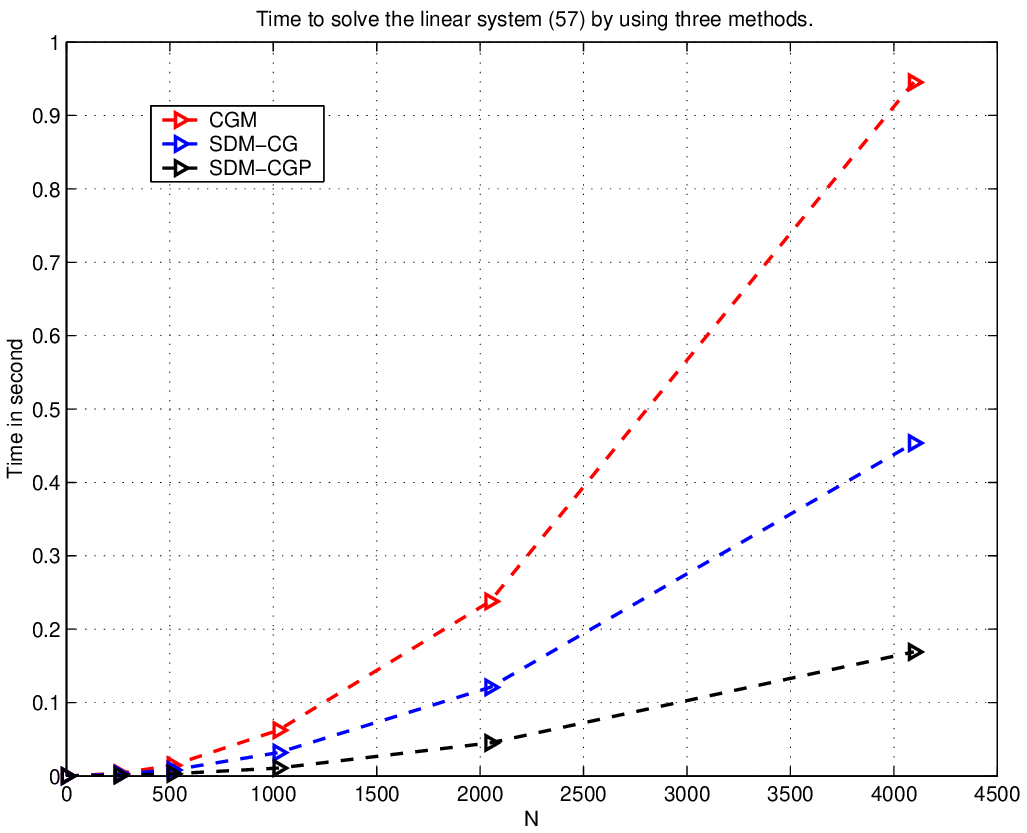}
		\qquad\qquad(a)\qquad\qquad\qquad\qquad(b)
		\caption{Computational times to setup (a) and to solve (b) the linear system \eqref{algebraic} or \eqref{equivalentsystem}, using three methods.}
		\label{fig:timessetupsolve}
	\end{figure} 
	
	\begin{table}[!h]
		\begin{center}
			\begin{minipage}{\textwidth}
				\caption{\small Number of iterations (\#iter) and CPU time (in seconds) to setup and solve Eq. \eqref{algebraic} or \eqref{equivalentsystem}.}\label{tab}
				\begin{tabular*}{\textwidth}{@{\extracolsep{\fill}}|l|c|ccccc|c|@{\extracolsep{\fill}}} \cline{1-8}	
					\multicolumn{2}{|c|}{\bf \# Unknowns}             & 256   & 512 & 1024 & 2048  &  4096 & \multirow{11}{*}{\rotatebox{90}{Estimated order of Convergence from theory}}		\\ \cline{1-7}
					\multirow{3}{*}{\textbf{\rotatebox{90}{CGM}}}     & \bf Setup (s)  & 0.108344 & 0.386053 &1.46583  & 5.76399  & 23.08585  & \\ \cline{2-7}
					& \bf Solve (s)  & 0.003717 & 0.014553 &0.062378 & 0.237861& 0.945212& \\ 	\cline{2-7}				 
					& \bf \#iter     & 35  	 & 33       &33	      & 33	    &33       &  \\  \cline{1-7}
					\multirow{3}{*}{\textbf{\rotatebox{90}{SDM-CG}}}     & \bf Setup (s)  & 0.105343 & 0.371125 &1.44551  & 5.64125  & 22.4844  & \\ \cline{2-7}
					& \bf Solve (s)  & 0.002453 & 0.008124 &0.031843 & 0.120663 & 0.453524 & \\ 	\cline{2-7}				 
					& \bf \#iter     & 23  	 & 23       & 22	      & 22	    & 22       &   \\  \cline{1-7}
					\multirow{3}{*}{\textbf{\rotatebox{90}{SDM-CGP}}}     & \bf Setup (s)  & 0.107933 & 0.380032 &1.42648  & 5.6033  & 23.004  & \\ \cline{2-7}
					& \bf Solve (s)  & 0.000864 & 0.002839 &0.010765 & 0.045048 & 0.169076 & \\ 	\cline{2-7}				 
					& \bf \#iter     & 11  	 & 11       & 11	      & 11	    & 11       &    \\ \cline{1-7}
					\multicolumn{2}{|c|}{$\|\bold{t}-\bold{t}_h\|_{\bold{L}^2(\Gamma_{0})\times \bold{L}^2(\Gamma_{1})}$ } & 0.00717593  & 0.00358792 &0.00179396 & 0.00089698 & 0.00044849 		&	\\	 \cline{1-8}	
					\multicolumn{2}{|c|}{\textbf{e.o.c}}           &  /   & 1.00001809   & 1.00000000 &1.00000000 & 1.00000000 & 	1    \\ \cline{1-8}	
				\end{tabular*}
			\end{minipage}
		\end{center}
	\end{table}

	In Table \ref{tab}, the first row lists the number of unknowns of the linear system \eqref{equivalentsystem} in BEM, while the fourth, seventh and tenth rows show the number of iterations (\#iters) for CGM, SDM-CG and SDM-CGP respectively.
	Rows 2, 5 and 8 present the total time (in seconds) to setup the linear system \eqref{equivalentsystem} using CGM, SDM-CG and SDM-CGP respectively, while Rows 3, 6 and 9 report the time (in second) taken to solve this system using these three methods respectively. When the boundary meshes is increased twofold, the number of Unknowns is doubled and we observe that the time to setup as well as to solve the linear system \eqref{equivalentsystem} for these three methods increases by approximately a factor of four. Figure \ref{fig:timessetupsolve} provides a clear visualization of this trend.
	
	Furthermore, it is important to note that the total time required to solve the system \eqref{equivalentsystem} is significantly lower when SDM-CGP is employed, compared to SDM-CG and CGM. Indeed, from  Rows 3, 6 and 9, SDM-CGP solves Eq. \eqref{equivalentsystem} three times faster than SDM-CG and six times faster than CGM.
	
	Finally, the eleventh and twelfth rows present error \( \bold{t} - \bold{t}_h \) in  the $L^2$-norm and the corresponding estimated order of convergence (eoc), respectively. We observe the linear convergence of the method, in agreement with the theoretical prediction given by Eq. \eqref{error2}.

	\begin{table}[h!] 
		\centering\scriptsize
		\caption{$\mathcal{N}=2048$, $R_0=0.45$, varying $R_1$.}\label{tab2}
		\begin{tabular}{@{}llccccccc@{}}
			\toprule
			& & \multicolumn{7}{c}{$R_1$ } \\
			\cmidrule(l){3-9}
			Methods &  & 0.15 & 0.20 & 0.25 & 0.30 & 0.35 & 0.40 & 0.42 \\
			\midrule
			\multirow{3}{*}{CGM} & Setup (s) & 5.76399 & 5.76706 & 5.75449 & 5.74736 & 5.78372 & 5.83322 & 5.90921 \\
			& Solve (s) & 0.23786 & 0.23596 & 0.21847 & 0.21148 & 0.22604 & 0.29481 & 0.32420 \\
			& \#iter & 33 & 33 & 33 & 33 & 33 & 40 & 45 \\
			\midrule
			\multirow{3}{*}{SDM-CG} & Setup (s) & 5.64125 & 5.66213 & 5.67312 & 5.71012 & 5.68842 & 5.65122 & 5.67222 \\
			& Solve (s) & 0.12066 & 0.12478 & 0.12456 & 0.12447 & 0.12857 & 0.13788 & 0.14678 \\
			& \#iter & 22 & 23 & 23 & 23 & 23 & 25 & 27 \\
			\midrule
			\multirow{3}{*}{SDM-CGP} & Setup (s) & 5.60330 & 5.61127 & 5.60569 & 5.62149 & 5.61429 & 5.60518 & 5.63136 \\
			& Solve (s) & 0.04505 & 0.04871 & 0.04865 & 0.04864 & 0.04931 & 0.05563 & 0.05894 \\
			& \#iter & 11 & 12 & 12 & 12 & 12 & 14 & 15 \\
			\midrule
			\multicolumn{2}{l}{$\|\mathbf t-\mathbf t_h\|_{\mathbf L^2(\Gamma_0)\times\mathbf L^2(\Gamma_1)}$} & 0.00089698 & 0.000926708 & 0.000959808 & 0.000997566 & 0.0010415 & 0.00109345 & 0.00111697 \\
			\bottomrule
		\end{tabular}
	\end{table}
	Table \ref{tab2} reports the results for $\mathcal{N}=2048$, $R_0=0.45$ and $R_1$ ranging from 0.15 to 0.42, i.e.,  $\dfrac{R_1}{R_0}\to 1$. We observe that, the setup times do not depend on $R_1$ and are the same for the three methods, since the setup is dominated by the assembly of the dense off-diagonal blocks, which is common to them; the gain of the semi-direct approach is therefore obtained in the solution phase. The number of iterations is almost independent of $R_1$ for $R_1/R_0 \leq 0.78$ and increases when the two boundaries get close, reaching 45 (CGM), 27 (SDM-CG) and 15 (SDM-CGP) for $R_1 = 0.42$; this is consistent with the stronger coupling between $\Gamma_0$ and $\Gamma_1$ through the factors $(R_1/R_0)^{|k|}$ of Lemma \ref{lemmaeigeinvalue}. The cost per iteration is independent of $R_1$, so the	variation of the solving time is entirely due to the iteration count. The  time to solve the system \eqref{algebraic} or \eqref{equivalentsystem} using these three methods increases when $\dfrac{R_1}{R_0}\to 1$. In addition, when SDM-CG is used, this time is two	times smaller than that of CGM, and that of SDM-CGP is six times smaller. The error increases moderately with $R_1$ (by 24.5\% from $R_1$ = 0.15 to 0.42), which reﬂects the dependence of the constant in \eqref{error2} on the exact solution.

	\section{Conclusion}
	In this work, we have developed an efficient numerical framework for solving the two-dimensional linear elasticity problem in a ring domain by combining the boundary element method with a semi-direct solution strategy. The elasticity equations were formulated as equivalent system of boundary integral equations, whose well-posedness was established using standard functional analysis tools. A Galerkin discretization based on one-periodic $\mathcal{B}$-splines provides accurate approximations with optimal convergence estimates in suitable Sobolev norms. By exploiting  the geometry of the domain and the properties of the $\mathcal{B}$-splines functions, we derived structured (circulant and block) matrices for the single layer operator that can be efficiently diagonalized via discrete Fourier matrices. This significantly reduces the computational cost.
	The double layer operator was stabilized through regularization using Günter derivatives and integration by parts, leading to an efficient discrete formulation. The resulting linear system, combining elasticity and Laplace contributions, is effectively solved using a semi-direct approach with CG techniques. 
	
	Overall, the proposed method offers a robust and computationally efficient framework for elasticity problems in multiply connected domains, with potential extensions to more complex geometries, three-dimensional setting, and nonlinear materials. 
	
	\subsubsection*{\textbf{Acknowledgements}:}	L. O. Ndjansi and J. D. Mukam were supported by the Deutsche Forschungsgemeinschaft (DFG, German Research Foundation) - Project Number 579977791.
	
	\subsubsection*{\textbf{Conflicts of interest}:} The authors declare no competing interests.

	\subsection*{\textbf{{Data informations:}}} All algorithms are implemented in C++ software, while graphics are produced using MATLAB software on Linux (Ubuntu) operating system. In addition, the computer used to test these numerical implementations has the following specifications: 1 TB hard drive, 8 GB RAM, Intel(R) Core(TM) i5-6200M @2.30 GHz $\&$ 2.40 GHz CPU.

\end{document}